\documentclass[11pt]{article}
\usepackage[T1]{fontenc}
\usepackage{amsmath,amssymb,amsthm}
\usepackage[margin=1in]{geometry}
\usepackage[colorlinks=true,linkcolor=blue,citecolor=blue,urlcolor=blue]{hyperref}

\newtheorem{theorem}{Theorem}[section]
\newtheorem{lemma}[theorem]{Lemma}
\newtheorem{proposition}[theorem]{Proposition}

\newtheorem{fact}[theorem]{Fact}
\theoremstyle{definition}
\newtheorem{definition}[theorem]{Definition}
\theoremstyle{remark}
\newtheorem{remark}[theorem]{Remark}

\newcommand{\cP}{\mathsf{P}}
\newcommand{\NP}{\mathsf{NP}}
\newcommand{\coNP}{\mathsf{coNP}}
\newcommand{\DP}{\mathsf{DP}}
\newcommand{\coDP}{\mathsf{coDP}}
\newcommand{\BH}{\mathsf{BH}}
\newcommand{\PH}{\mathsf{PH}}
\newcommand{\UP}{\mathsf{UP}}
\newcommand{\FewP}{\mathsf{FewP}}
\newcommand{\SAT}{\mathrm{SAT}}
\newcommand{\Sig}[1]{\Sigma^{p,A}_{#1}}
\newcommand{\Pii}[1]{\Pi^{p,A}_{#1}}
\newcommand{\bits}{\{0,1\}}
\newcommand{\dead}{\dagger}
\newcommand{\W}{\mathcal{W}}
\newcommand{\dom}{\operatorname{dom}}
\newcommand{\cell}{\mathrm{cell}}
\newcommand{\slot}{\mathrm{slot}}
\newcommand{\enc}{\mathrm{enc}}
\newcommand{\CDT}{\mathrm{CDT}}
\newcommand{\Pth}{\mathrm{Pth}}
\newcommand{\pth}{\operatorname{path}}
\newcommand{\depth}{\operatorname{depth}}
\newcommand{\rst}{{\restriction}}

\title{An oracle relative to which the Boolean hierarchy collapses\\ to its second level and $\Sigma^p_2\neq\Pi^p_2$}
\author{Mohammad Assem Mahmoud\\ University of Toronto Mississauga}
\date{December 2026}

\begin{document}
\maketitle

\begin{abstract}
We construct a recursive oracle $A$ relative to which the Boolean hierarchy collapses to its second level,
$\BH^A=\DP^A=\coDP^A$, while $\Sigma^{p,A}_2\neq\Pi^{p,A}_2$; the separation is witnessed by a unary language.
Relative to the same oracle the polynomial hierarchy equals $\Sigma^{p,A}_3$,
$\cP^{\NP^A}=\DP^A$, and one query to $\NP^A$ is strictly weaker than two.
In particular the Boolean hierarchy collapses and differs from the polynomial hierarchy,
which answers Problem~5.4 of Fortnow's list of open oracle questions.
The collapse is enforced by positive codings that must remain correct when one row of an exponentially large oracle table is emptied;
the construction achieves this with two random restrictions per coding layer over a large alphabet.
\end{abstract}

\section{Introduction}\label{sec:intro}

\subsection{The result}

Write $\DP^A$ for the class of languages $B\setminus C$ with $B,C\in\NP^A$, $\coDP^A$ for the class of their complements,
and $\BH^A$ for the Boolean closure of $\NP^A$.
Fortnow's survey of open oracle questions \cite[Problem~5.4]{Fortnow21} asks for an oracle relative to which the
Boolean hierarchy collapses yet differs from the polynomial hierarchy.

\begin{theorem}[Main theorem]\label{thm:main}
There are a recursive oracle $A$ and a unary language $L^A$ such that the following hold.
\begin{enumerate}
\item[\textup{(i)}] $\BH^A=\DP^A=\coDP^A$ and $\NP^A\neq\coNP^A$.
\item[\textup{(ii)}] $L^A\in\Sig2\setminus\Pii2$. For every $n$ the existential witness in the $\Sig2$ definition of $1^n\in L^A$ is unique when it exists.
\item[\textup{(iii)}] $\PH^A=\Sig3=\Pii3$.
\item[\textup{(iv)}] $\cP^{\NP^A[1]}\subsetneq\cP^{\NP^A[2]}=\cP^{\NP^A}=\DP^A$.
\item[\textup{(v)}] Every language in $\DP^A$ is the difference of a language in $\FewP^A$ and a language in $\UP^A$.
\end{enumerate}
In particular $\BH^A=\DP^A\subseteq\Sig2\cap\Pii2\subsetneq\Sig2\subseteq\PH^A$.
\end{theorem}

So relative to $A$ the Boolean hierarchy collapses exactly at its second level and the polynomial hierarchy collapses exactly at its third.
Moreover $\cP^{\NP^A[k]}=\cP^{\NP^A[k+1]}$ for every $k\ge2$ while $\BH^A\neq\PH^A$. So no relativizing argument can show that a collapse of the bounded query hierarchy at a level $k\ge2$ makes the Boolean hierarchy equal to the polynomial hierarchy, a question raised in \cite{Update}.

\subsection{Related work}\label{sec:related}

\paragraph{Collapses from a collapse of the Boolean hierarchy.}
Kadin \cite{Kadin} showed that the polynomial hierarchy collapses to its third level if the Boolean hierarchy collapses.
Chang and Kadin \cite{CK} sharpened this: if the Boolean hierarchy collapses to its $k$-th level, then $\PH$ is contained in the $k$-th level of the Boolean hierarchy over $\Sigma^p_2$.
They ask whether this is optimal for $k\ge2$, or whether the hypothesis even puts $\PH$ into the $k$-th level of the Boolean hierarchy over $\NP$.
Beigel, Chang and Ogihara \cite{BCO} improved the bound to a smaller class that still lies above $\Sigma^p_2$.
These are hard/easy arguments and they relativize; Proposition~\ref{prop:sigma3} is the relativized $\Sigma^p_3$ version for $k=2$.
Theorem~\ref{thm:main} shows that relativizing arguments cannot bring the collapse down to $\Sigma^p_2$: relative to $A$ we have $\DP=\coDP$ and $\Sigma^p_2\ne\Pi^p_2$.
In particular, in relativized form and for $k=2$, the answer to the second alternative of Chang and Kadin's question is negative: $\DP^A=\coDP^A$ but $\PH^A\not\subseteq\DP^A$.

Buhrman, Chang and Fortnow \cite{BCF} proved that $\coNP\subseteq\NP/1$ if and only if $\PH$ collapses to $\DP$. Relative to $A$ the hierarchy does not collapse to $\DP$.
So, provided the proof of the forward direction relativizes, which we have not checked, $\coNP^A\not\subseteq\NP^A/1$; on the other hand $\coNP^A\subseteq\NP^A/\mathrm{poly}$ by the advice constructed in the proof of Proposition~\ref{prop:sigma3}.

\paragraph{Two queries.}
The hypothesis $\cP^{\NP[1]}=\cP^{\NP[2]}$ is stronger than $\DP=\coDP$, because $\cP^{\NP[1]}\subseteq\DP\cap\coDP$ and $\DP\subseteq\cP^{\NP[2]}$.
Buhrman and Fortnow \cite{BF} derived several collapses from it, among them $\cP^{\NP}=\cP^{\NP[1]}$, and constructed an oracle relative to which it holds and $\NP\neq\coNP$.
The implication ``$\DP=\coDP$ implies $\cP^{\NP}\subseteq\DP$'' is attributed to them by Chang \cite{Chang01}; Proposition~\ref{prop:pnp} is this statement, with a proof that makes the oracle access explicit.
Hemaspaandra, Hemaspaandra and Hempel \cite{HHH} showed that for $k>2$ the equality of one and two queries to $\Sigma^p_k$ implies $\Sigma^p_k=\Pi^p_k$, and \cite{BF} extends this to $k=2$; these downward collapses concern queries to higher levels.
Fortnow, Pavan and Sengupta \cite{FPS} showed that $\cP^{\NP[1]}=\cP^{\NP[2]}$ implies $\PH=\mathsf S^p_2$, in particular $\Sigma^p_2=\Pi^p_2$, by a relativizing proof.
Hence any oracle with $\Sigma^p_2\neq\Pi^p_2$ must separate one query from two; part (iv) of Theorem~\ref{thm:main} proves this separation directly for $A$.

\paragraph{The open oracle question.}
Fortnow's survey \cite[Problem~5.4]{Fortnow21} lists the problem as open. It points out that the known consequences of $\cP^{\NP[1]}=\cP^{\NP[2]}$ relativize, and that a negative answer would need,
among other things, a relativizable proof that every collapse $\cP^{\NP[k]}=\cP^{\NP[k+1]}$ has the same consequences. Relative to $A$ we have $\cP^{\NP[k]}=\cP^{\NP[k+1]}$ for every $k\ge2$, since both classes equal $\DP$, and $\PH\not\subseteq\mathsf S^p_2$,
since $\mathsf S^p_2\subseteq\Sigma^p_2\cap\Pi^p_2$; so this step fails for every $k\ge2$ in relativized form.
Fortnow's draft of December 2026 \cite{Update} still lists the oracle question as open. It reports the theorem of \cite{TwoQueries} that $\cP^{\NP[1]}=\cP^{\NP[2]}$ implies $\PH=\cP^{\NP[1]}$, whose proof does not relativize as it stands.
It also asks whether a collapse $\cP^{\NP[k]}=\cP^{\NP[k+1]}$ for some $k>1$ makes the Boolean hierarchy equal to the polynomial hierarchy. Relative to $A$ the collapse holds for every $k\ge2$ while $\BH\neq\PH$, so for no $k\ge2$ does a positive answer have a relativizing proof.
Our oracle says nothing about the two-query hypothesis itself, which fails relative to $A$. Whether there is an oracle relative to which $\cP^{\NP[1]}=\cP^{\NP[2]}\neq\PH$ is open; \cite{Update} asks this as well.

\paragraph{Technique.}
Random restrictions and the switching lemma \cite{Hastad} are the standard tool for oracles that control the levels of the polynomial hierarchy; Ko \cite{Ko} constructed oracles relative to which the hierarchy has exactly $k$ levels.
We use the switching lemma for variables with a large alphabet, proved by Razborov's encoding method \cite{Razborov,Beame}. To our knowledge the new ingredient is the use of coding addresses whose membership is a function of the table and which remain correct under every single-row deletion,
in particular the secondary markers of Section~\ref{sec:batch}.

\subsection{Outline of the construction}\label{sec:outline}

The oracle contains, for each $n$, a \emph{table} with $2^n$ rows. In the final oracle every row carries exactly one mark, except that at
infinitely many chosen lengths $n$ one row may be empty; $L^A$ is the set of $1^n$ whose table has an empty row.
For a pair $P=(X,Y)$ of oracle circuits put $E_P^A=\neg\SAT^A(X)\lor\SAT^A(Y)$; this predicate is hard for $\coDP^A$.
For every $P$ the oracle reserves two sets of addresses, \emph{slot}~1 and \emph{slot}~2, at a length polynomially larger than $P$, and the
construction maintains the \emph{slot equation}
\[
   E_P^A\iff \text{slot 1 of $P$ is nonempty and slot 2 of $P$ is empty.}
\]
The right-hand side is a $\DP^A$ predicate, so $\coDP^A\subseteq\DP^A$.

To separate $\Sig2$ from $\Pii2$ at a length $n$ we must be able to choose, at the very end of a stage, between a \emph{full} table and the
same table with one row emptied, without disturbing the slot equations. The slot contents therefore cannot be chosen after the fact:
they must be a function of the table, and this function must be correct for the full table and for all of its single-row deletions.
Three ideas make this possible.

\begin{itemize}
\item Every oracle address introduced during a stage is governed by a \emph{term}: a partial assignment of labels to rows. The address is in
the oracle exactly when the table agrees with the term; a deleted row agrees with no term that mentions it.
Thus an address that is positive in a deleted table stays positive however the missing label is filled in, and an address that is negative
becomes positive for at most one filling. A nondeterministic computation with fewer queries than labels therefore transfers from a deleted
table to some full completion.
\item Random restrictions over the large label alphabet turn each $\SAT$ test into a shallow decision tree over the rows that remain free. If the tree
does not read a row, emptying that row does not change the answer.
The slots of $P$ receive a \emph{primary marker} whose term is the path of the tree $F$ computing $E_P$; it is correct in the full table and under
every deletion of a row that $F$ does not read.
\item Deleting a row $h$ that $F$ reads destroys the primary marker. For this case slot~1 receives \emph{secondary markers}: the marker for row $i$
is governed by a tree that never reads $i$, simulates $F$ on all possible labels of $i$, and then evaluates $E_P$ for the table without row $i$.
Because it follows every continuation of $F$, it reads every other row on the actual path of $F$; hence it is destroyed by exactly those other deletions
for which it would be wrong. A second random restriction makes these trees shallow, so their paths fit into an address.
\end{itemize}

The remaining statements of Theorem~\ref{thm:main} follow from the slot equations by relativizing arguments, except for the separation of one query from two,
which uses one more diagonalization of the same kind.

\subsection{Organisation}

Section~\ref{sec:prelim} fixes the circuit model, the size measure and the address formats.
Section~\ref{sec:worlds} defines the family of oracles considered during a stage.
Section~\ref{sec:dnf} expands $\SAT$ tests as DNFs and proves stability under the deletion of an unread row.
Section~\ref{sec:restr} proves the two restriction lemmas.
Section~\ref{sec:batch} constructs the markers of one coding layer and proves the slot equation in every member of the family.
Section~\ref{sec:stage} assembles a stage, Section~\ref{sec:oracle} defines the oracle and proves parts (i) and (ii), and
Section~\ref{sec:cons} proves parts (iii)--(v).

Section~\ref{sec:remarks} closes with an open question.

\section{Preliminaries}\label{sec:prelim}

All logarithms are to base $2$. For a positive integer $K$ we write $[K]=\{0,1,\dots,K-1\}$.
Strings are over $\bits$, and $|q|$ is the length of the string $q$. An \emph{oracle} is a set of strings.

\subsection{Oracle circuits and their size}

An \emph{oracle circuit} $X$ has input bits $z_1,\dots,z_k$ and gates $g_1,\dots,g_r$ listed in topological order.
A gate is a constant $0$ or $1$, a negation, a binary conjunction or disjunction, or an \emph{oracle gate} with an ordered list of
$\ell\ge 0$ predecessors; predecessors are input bits or earlier gates. The number $\ell$ is the \emph{fan-in} of the oracle gate.
Relative to an oracle $A$ and on input $z\in\bits^k$ an oracle gate outputs $1$ exactly when the string formed by the values of its predecessors,
its \emph{address}, belongs to $A$. The output of $X$ is the value of $g_r$, written $X^A(z)$, and
\[
   \SAT^A(X)=1\iff X^A(z)=1\text{ for some }z\in\bits^k .
\]
For a pair $P=(X,Y)$ of oracle circuits put
\[
   E_P^A=\neg\,\SAT^A(X)\ \lor\ \SAT^A(Y).
\]

We fix an injective binary encoding $\langle\cdot\rangle$ of pairs of oracle circuits in which every gate is listed together with the explicit list of its
predecessors. The \emph{size} of a pair $P$ is the length $s=|\langle P\rangle|$ of its encoding. The only properties of the encoding that we use are:
\begin{itemize}
\item[(S1)] if $P=(X,Y)$ has size $s$, then each of $X$ and $Y$ has at most $s$ input bits and fewer than $s$ oracle gates, and every oracle gate of $X$ or $Y$ has fan-in less than $s$;
\item[(S2)] the set of encodings is decidable in polynomial time, and $X^A(z)$ can be computed in time polynomial in $s$ with oracle $A$.
\end{itemize}
Property (S1) is how oracle address lengths count towards size: an oracle gate with fan-in $\ell$ contributes at least $\ell$ bits to the encoding,
so a pair of size $s$ can only ask about strings of length less than $s$. We use the same conventions for single circuits and write $|\langle X\rangle|$ for the size of $X$.

\subsection{Relativized classes}

$\NP^A$, $\coNP^A$, $\Sig k$, $\Pii k$ and $\PH^A$ have their usual meaning.
$\UP^A$ and $\FewP^A$ consist of the languages accepted by nondeterministic polynomial-time oracle machines that have, on every input and relative to $A$,
at most one, respectively at most polynomially many, accepting paths.
Let $\SAT^A$ also denote the language $\{\langle X\rangle:\SAT^A(X)=1\}$. By Fact~\ref{fact:cl} it is complete for $\NP^A$, and we define
$\cP^{\NP^A}=\cP^{\SAT^A}$ and, for $k\ge 1$, $\cP^{\NP^A[k]}$ as the class of languages decided by deterministic polynomial-time machines that make at most $k$ queries
to $\SAT^A$ on every input.

\begin{fact}[Cook--Levin with oracle gates]\label{fact:cl}
For every nondeterministic polynomial-time oracle machine $M$ there is a polynomial-time computable function $x\mapsto X_x$, not depending on any oracle,
such that for every oracle $A$ and every $x$: $M^A$ accepts $x$ if and only if $\SAT^A(X_x)=1$.
\end{fact}

\begin{proof}[Proof sketch]
Let $M$ run in time $p(|x|)$. The circuit $X_x$ takes the nondeterministic choices of $M$ as its input and simulates the computation step by step in the usual way.
For every step $\tau\le p(|x|)$ and every length $\ell\le p(|x|)$ it contains one oracle gate fed with the first $\ell$ cells of the query tape at step $\tau$;
the answer used at step $\tau$ is selected among these gates by a multiplexer controlled by the actual length of the query, and is ignored unless $M$ is in its query state.
The additional oracle gates ask about strings that $M$ does not query, and their answers do not influence the output.
\end{proof}

\begin{lemma}\label{lem:hard}
Let $M_1,M_2$ be nondeterministic polynomial-time oracle machines and, for an oracle $A$, let
\[
   B^A=\{x:\ M_1^A\text{ rejects }x\text{ or }M_2^A\text{ accepts }x\},
\]
so that $B^A$ is a typical language in $\coDP^A$. There is a polynomial-time computable function $f$, not depending on $A$, with
$x\in B^A\iff E^A_{f(x)}=1$ for all $x$ and $A$. Moreover the language $\{\langle P\rangle: E_P^A=1\}$ is in $\coDP^A$.
\end{lemma}

\begin{proof}
Let $f(x)=(X_x,Y_x)$ with $X_x,Y_x$ given by Fact~\ref{fact:cl} for $M_1,M_2$. For the last statement,
\[\{\langle P\rangle:E_P^A=0\}=\{\langle X,Y\rangle:\SAT^A(X)=1\}\setminus\{\langle X,Y\rangle:\SAT^A(Y)=1\}\]
is a difference of two $\NP^A$ languages by (S2). Adding the strings that do not encode a pair to the first of the two sets gives the complement of $\{\langle P\rangle:E_P^A=1\}$ as such a difference.
\end{proof}

\subsection{Addresses, slots and the test language}\label{sec:addresses}

The oracle uses two disjoint address formats.

\paragraph{Cells.} For $n\ge 1$ and $x,y\in\bits^n$ let $\cell(x,y)=1xy$, a string of length $2n+1$. The strings $\cell(x,y)$ with $|x|=|y|=n$ form the \emph{table of size $n$};
$x$ is the \emph{row} and $y$ the \emph{label}. Row $x$ is \emph{empty} in $A$ if $\cell(x,y)\notin A$ for all $y\in\bits^n$. The test language is
\[
   L^A=\{1^n:\ \text{some row }x\in\bits^n\text{ of the table of size $n$ is empty in }A\}.
\]
Clearly $L^A\in\Sig2$: $1^n\in L^A\iff\exists x\in\bits^n\ \forall y\in\bits^n\ \cell(x,y)\notin A$.

\paragraph{Slots.} For $s\ge 0$ put $\lambda(s)=(s+2)^8$ and $W(s)=\lambda(s)-s-2$. For a pair $P$ of size $s$, $\sigma\in\{1,2\}$ and $u\in\bits^{W(s)}$ let
\[
   \slot(P,\sigma,u)=0\,\langle P\rangle\,\bar\sigma\,u ,\qquad \bar 1=0,\ \bar 2=1 ,
\]
a string of length $\lambda(s)$. Since $\lambda$ is injective, the length of a slot address determines $s$, and then $P$, $\sigma$ and the \emph{witness} $u$ can be read off.
Cells begin with $1$ and slot addresses with $0$, so the two formats are disjoint. Write
\[
   S^A_\sigma(P)=1\iff \slot(P,\sigma,u)\in A\text{ for some }u\in\bits^{W(s)} .
\]

\begin{definition}\label{def:se}
The \emph{slot equation} for the pair $P$ holds in $A$ if
\[
   E_P^A=1\iff S_1^A(P)=1\text{ and }S_2^A(P)=0. \tag{SE}
\]
\end{definition}

By (S1), $E_P^A$ depends only on the strings of $A$ of length less than $s$, whereas the slots of $P$ consist of strings of length $(s+2)^8>s$. This is what allows the slots of $P$ to be
defined after everything that $P$ can ask about.

\begin{lemma}\label{lem:se-collapse}
If the slot equation holds in $A$ for every pair $P$, then $\BH^A=\DP^A=\coDP^A$.
\end{lemma}

\begin{proof}
Let $B^A\in\coDP^A$ and let $f$ be as in Lemma~\ref{lem:hard}. Then $x\in B^A$ iff $S_1^A(f(x))=1$ and $S_2^A(f(x))=0$. Each of the predicates $S_\sigma^A(f(x))=1$ is in $\NP^A$:
guess a witness $u$ of length $W(|\langle f(x)\rangle|)$, which is polynomial in $|x|$, and query $\slot(f(x),\sigma,u)$. Hence $B^A\in\DP^A$, so $\coDP^A\subseteq\DP^A$, and taking complements gives equality.
$\DP^A$ is closed under intersection, because $(B_1\setminus C_1)\cap(B_2\setminus C_2)=(B_1\cap B_2)\setminus(C_1\cup C_2)$; being now closed under complement as well,
it is closed under all Boolean operations. Since $\NP^A\subseteq\DP^A\subseteq\BH^A$, we get $\BH^A=\DP^A$.
\end{proof}

\section{Worlds and term-defined oracles}\label{sec:worlds}

Throughout Sections~\ref{sec:worlds}--\ref{sec:batch} we fix integers $n\ge1$ and $1\le b\le n$, put $K=2^b$, and call the elements of $[K]$ \emph{labels}.
A label $c\in[K]$ is identified with its $b$-bit binary representation, and the cell of row $x\in\bits^n$ with label $c$ is $\cell(x,0^{n-b}c)$.
We also fix the lexicographic order on rows. $V$ always denotes a finite set of rows, the rows that are currently \emph{free}.

\begin{definition}[Terms and worlds]\label{def:worlds}
A \emph{term} over $V$ is a partial function $\tau$ from $V$ to $[K]$; its \emph{size} $|\tau|$ is $|\dom\tau|$. Two terms are \emph{consistent} if they agree on the common part of their domains.
A \emph{world} over $V$ is a function $w:V\to[K]\cup\{\bot\}$ that takes the value $\bot$ at most once. It is \emph{full} if it never takes the value $\bot$, that is, if $w\in[K]^V$,
and it is a \emph{deletion of $h$} if $w(h)=\bot$. $\W(V)$ is the set of all worlds over $V$.
For $v\in[K]^V$, $h\in V$ and $a\in[K]\cup\{\bot\}$ we write $v[h/a]$ for the world that agrees with $v$ outside $h$ and takes the value $a$ at $h$.
A world $w$ \emph{satisfies} a term $\tau$, written $w\models\tau$, if $w(r)=\tau(r)$ for every $r\in\dom\tau$.
\end{definition}

Terms take values in $[K]$ only. Hence a deletion of $h$ satisfies no term whose domain contains $h$, and
\begin{equation}\label{eq:delsat}
   v[h/\bot]\models\tau\iff h\notin\dom\tau\text{ and }v\models\tau .
\end{equation}

\begin{definition}[Term families]\label{def:family}
A \emph{term family} over $V$ of \emph{reach} $M$ is a function $\Theta$ that assigns to every string $q$ of length at most $M$ either a term $\Theta(q)$ over $V$ or the symbol $\dead$
(``dead''). For a world $w\in\W(V)$ the oracle defined by $\Theta$ in $w$ is
\[
   A^w_\Theta=\{q:\ |q|\le M,\ \Theta(q)\neq\dead,\ w\models\Theta(q)\}.
\]
The \emph{width} of $\Theta$ is the largest size of a term $\Theta(q)$.
\end{definition}

An address with the empty term belongs to $A^w_\Theta$ in every world, and a dead address in none.
The family of oracles considered during a stage of the construction is $\{A^w_\Theta:w\in\W(V)\}$ for a term family $\Theta$ that grows, and a set $V$ that shrinks, as the stage proceeds.
The full worlds describe tables in which every free row has exactly one mark, and the deletions describe the same tables with one free row emptied.
The slot addresses are governed by terms as well, so their membership changes with the world.
Equivalently, the membership of every address is computed by a decision tree over the free rows which, on every accepting path, requires a unique label for each row that it reads,
and which answers $0$ as soon as it would read the missing row.

\begin{definition}[Restrictions]\label{def:restriction}
A \emph{restriction} of $V$ is a function $\rho:V\to[K]\cup\{*\}$. Its \emph{free set} is $\rho^{-1}(*)$, and its \emph{fixed part} is the term $\rho\rst(V\setminus\rho^{-1}(*))$,
which we also denote by $\rho$. For a world $w'$ over the free set $V'$ of $\rho$, $\rho\circ w'$ is the world over $V$ that agrees with $\rho$ on $V\setminus V'$ and with $w'$ on $V'$.
For a term family $\Theta$ over $V$ the restricted family $\Theta|\rho$ over $V'$ has the same reach and is given by
\[
   (\Theta|\rho)(q)=\begin{cases}\dead&\text{if }\Theta(q)=\dead\text{ or }\Theta(q)\text{ is inconsistent with }\rho,\\ \Theta(q)\rst V'&\text{otherwise.}\end{cases}
\]
If $\rho_1$ is a restriction of $V$ with free set $V_1$ and $\rho_2$ a restriction of $V_1$, then $\rho_1\rho_2$ denotes the restriction of $V$ that agrees with $\rho_1$ outside $V_1$ and with $\rho_2$ on $V_1$.
\end{definition}

\begin{lemma}\label{lem:restrict-family}
Let $\Theta$ be a term family over $V$ and $\rho$ a restriction of $V$ with free set $V'$. For every world $w'\in\W(V')$ we have $A^{w'}_{\Theta|\rho}=A^{\rho\circ w'}_\Theta$.
Moreover $(\Theta|\rho_1)|\rho_2=\Theta|\rho_1\rho_2$.
\end{lemma}

\begin{proof}
Let $\tau=\Theta(q)\neq\dead$. The world $\rho\circ w'$ satisfies $\tau$ if and only if $\tau$ agrees with $\rho$ on the fixed rows in its domain, that is, $\tau$ is consistent with $\rho$,
and $w'$ satisfies $\tau\rst V'$. This is the condition for $q\in A^{w'}_{\Theta|\rho}$. The second statement is immediate from the definitions.
\end{proof}

The next two lemmas are the only properties of term families that the diagonalizations use.

\begin{lemma}[One label]\label{lem:onelabel}
Let $\Theta$ be a term family over $V$, $v\in[K]^V$, $h\in V$ and $q$ a string.
\begin{enumerate}
\item[\textup{(a)}] If $q\in A^{v[h/\bot]}_\Theta$, then $q\in A^{v[h/c]}_\Theta$ for every $c\in[K]$.
\item[\textup{(b)}] If $q\notin A^{v[h/\bot]}_\Theta$, then $q\in A^{v[h/c]}_\Theta$ for at most one $c\in[K]$.
\end{enumerate}
\end{lemma}

\begin{proof}
Let $\tau=\Theta(q)$; if $\tau=\dead$ both statements are trivial. (a) By \eqref{eq:delsat}, $h\notin\dom\tau$ and $v\models\tau$, so $v[h/c]\models\tau$ for all $c$.
(b) If $v[h/c]\models\tau$ and $v[h/c']\models\tau$ with $c\ne c'$, then $h\notin\dom\tau$ and hence $v[h/\bot]\models\tau$, contrary to the assumption.
\end{proof}

\begin{lemma}[Transfer]\label{lem:transfer}
Let $\Theta$ be a term family over $V$ of reach $M$, and let $X$ be an oracle circuit with $m$ oracle gates, each of fan-in at most $M$.
Let $v\in[K]^V$ and $h\in V$. For every input $z$ of $X$ there is a set $B_z\subseteq[K]$ with $|B_z|\le m$ such that for every $c\in[K]\setminus B_z$ each gate of $X$ takes on input $z$ the same value
relative to $A^{v[h/c]}_\Theta$ as relative to $A^{v[h/\bot]}_\Theta$. Consequently, if $m<K$ and $\SAT^{A^{v[h/\bot]}_\Theta}(X)=1$, then $\SAT^{A^{v[h/c]}_\Theta}(X)=1$ for at least $K-m$ labels $c$.
\end{lemma}

\begin{proof}
Let $q_1,\dots,q_m$ be the addresses of the oracle gates of $X$ on input $z$ relative to $A^{v[h/\bot]}_\Theta$, in topological order. Let $B_z$ consist of the labels $c$ such that for some $j$,
$q_j\notin A^{v[h/\bot]}_\Theta$ and $q_j\in A^{v[h/c]}_\Theta$. By Lemma~\ref{lem:onelabel}(b), $|B_z|\le m$. Let $c\notin B_z$. By induction along the topological order all gates take the same values in both computations:
for an oracle gate the predecessors have equal values by the induction hypothesis, so the address is the same string $q_j$; if $q_j\in A^{v[h/\bot]}_\Theta$ then $q_j\in A^{v[h/c]}_\Theta$ by Lemma~\ref{lem:onelabel}(a),
and if $q_j\notin A^{v[h/\bot]}_\Theta$ then $q_j\notin A^{v[h/c]}_\Theta$ because $c\notin B_z$. The last statement follows by taking an accepting input $z$.
\end{proof}

\section{The DNF expansion of a satisfiability test}\label{sec:dnf}

\subsection{Decision trees}

\begin{definition}\label{def:tree}
A \emph{decision tree} over a set $U$ of rows is a finite rooted tree in which every internal node is labelled by a row of $U$ and has $K$ children indexed by $[K]$,
no row labels two nodes of the same root-to-leaf path, and every leaf carries a value (in $\bits$ unless stated otherwise).
For $v\in[K]^U$ the \emph{run} of the tree $\mathcal T$ on $v$ starts at the root and moves from a node labelled $r$ to its child with index $v(r)$; $\mathcal T(v)$ is the value of the leaf reached,
and $\pth(\mathcal T,v)$ is the term consisting of the rows read during the run with their values. A \emph{branch} of $\mathcal T$ is a term of the form $\pth(\mathcal T,v)$.
The \emph{depth} of $\mathcal T$ is the largest size of a branch. A row is \emph{read} by the run on $v$ if it is in $\dom\pth(\mathcal T,v)$.
\end{definition}

Distinct branches of a decision tree are inconsistent, and every $v\in[K]^U$ satisfies exactly one branch, namely $\pth(\mathcal T,v)$.
Whether the run on $v$ reads a row $h$ does not depend on $v(h)$, since the run up to the first node labelled $h$ does not.

For decision trees $\mathcal T_1,\mathcal T_2$ over $U$ we write $\mathcal T_1\rhd\mathcal T_2$ for the decision tree that runs $\mathcal T_1$ and then $\mathcal T_2$,
where a node of $\mathcal T_2$ labelled by a row that has already been read is skipped by moving to the child indexed by the value read; its leaves carry the pair of values of the two trees.
Then $\pth(\mathcal T_1\rhd\mathcal T_2,v)=\pth(\mathcal T_1,v)\cup\pth(\mathcal T_2,v)$ and $\depth(\mathcal T_1\rhd\mathcal T_2)\le\depth(\mathcal T_1)+\depth(\mathcal T_2)$.

\subsection{Paths of a single address}

Let $\Theta$ be a term family over $V$. The membership of one address in $A^w_\Theta$ is decided by reading the rows of its term in increasing order and stopping at the first disagreement.
The possible outcomes of this procedure are the following terms.

\begin{definition}\label{def:pth}
Let $q$ be a string with $\Theta(q)=\tau$. If $\tau=\dead$, put $\Pth^1(q)=\emptyset$ and $\Pth^0(q)=\{\emptyset\}$ (the set containing only the empty term).
Otherwise let $r_1<\dots<r_k$ be the rows in $\dom\tau$ and put
\[
  \Pth^1(q)=\{\tau\},\qquad
  \Pth^0(q)=\bigl\{\tau\rst\{r_1,\dots,r_{j-1}\}\cup\{r_j\mapsto c\}\ :\ 1\le j\le k,\ c\in[K]\setminus\{\tau(r_j)\}\bigr\}.
\]
For $h\in V$ the sets $\Pth^1_h(q),\Pth^0_h(q)$ are defined as follows. If $\tau=\dead$ or $h\notin\dom\tau$, they equal $\Pth^1(q),\Pth^0(q)$. If $h=r_{j_0}$, then $\Pth_h^1(q)=\emptyset$ and
\[
  \Pth^0_h(q)=\bigl\{\tau\rst\{r_1,\dots,r_{j-1}\}\cup\{r_j\mapsto c\}\ :\ 1\le j<j_0,\ c\neq\tau(r_j)\bigr\}\ \cup\ \bigl\{\tau\rst\{r_1,\dots,r_{j_0-1}\}\bigr\}.
\]
\end{definition}

The last term in $\Pth^0_h(q)$ is the outcome ``the procedure reached the missing row''. All terms in these sets have size at most $|\tau|$.

\begin{lemma}\label{lem:pth}
Let $q$ be a string, $v\in[K]^V$ and $h\in V$.
\begin{enumerate}
\item[\textup{(a)}] Exactly one $p\in\Pth^1(q)\cup\Pth^0(q)$ satisfies $v\models p$, and $p\in\Pth^1(q)$ iff $q\in A^v_\Theta$.
\item[\textup{(b)}] No term in $\Pth^1_h(q)\cup\Pth^0_h(q)$ has $h$ in its domain. Exactly one $p\in\Pth_h^1(q)\cup\Pth_h^0(q)$ satisfies $v\models p$, and $p\in\Pth_h^1(q)$ iff $q\in A^{v[h/\bot]}_\Theta$.
\item[\textup{(c)}] If $p\in\Pth^\varepsilon(q)$ for some $\varepsilon\in\bits$ and $h\notin\dom p$, then $p\in\Pth^\varepsilon_h(q)$.
\end{enumerate}
\end{lemma}

\begin{proof}
Let $\tau=\Theta(q)$. If $\tau=\dead$ everything is trivial, so let $\dom\tau=\{r_1<\dots<r_k\}$.

(a) If $v\models\tau$, then $v$ satisfies $\tau$ and none of the terms in $\Pth^0(q)$, each of which disagrees with $\tau$ at some row. Otherwise let $j$ be least with $v(r_j)\neq\tau(r_j)$;
then $v$ satisfies the term of $\Pth^0(q)$ with this $j$ and $c=v(r_j)$, and no other term of $\Pth^0(q)\cup\Pth^1(q)$.

(b) If $h\notin\dom\tau$, the sets coincide with those of (a), no term mentions $h$, and $q\in A^{v[h/\bot]}_\Theta$ iff $q\in A^v_\Theta$ by \eqref{eq:delsat}.
Let $h=r_{j_0}$. By construction no term of $\Pth^0_h(q)$ mentions $r_{j_0}$, and $q\notin A^{v[h/\bot]}_\Theta$ by \eqref{eq:delsat}, in accordance with $\Pth^1_h(q)=\emptyset$.
If $v$ agrees with $\tau$ on $r_1,\dots,r_{j_0-1}$, then $v$ satisfies the last term of $\Pth^0_h(q)$ and no other; otherwise it satisfies exactly the term given by the least $j<j_0$ with $v(r_j)\ne\tau(r_j)$ and $c=v(r_j)$.

(c) For $\varepsilon=1$ we have $p=\tau$ and $h\notin\dom\tau$, so $\Pth^1_h(q)=\{\tau\}$. For $\varepsilon=0$, $p$ is given by some $j$ and $c$ and $\dom p=\{r_1,\dots,r_j\}$;
if $h\notin\dom\tau$ there is nothing to prove, and if $h=r_{j_0}$ then $h\notin\dom p$ forces $j<j_0$, so $p\in\Pth^0_h(q)$.
\end{proof}

\subsection{Certificates}

Let $\Theta$ be a term family over $V$ of reach $M$ and let $X$ be an oracle circuit whose oracle gates $g_1,\dots,g_m$, in topological order, all have fan-in at most $M$.
For an input $z$ and $\beta\in\bits^m$ the \emph{$\beta$-evaluation} of $X$ on $z$ evaluates the gates in order, giving the oracle gate $g_j$ the value $\beta_j$.
Let $q_j(z,\beta)$ be the address of $g_j$ in this evaluation; it depends on $z$ and $\beta_1,\dots,\beta_{j-1}$ only.

\begin{definition}\label{def:cert}
A \emph{certificate} for $X$ (with respect to $\Theta$) is a tuple $\kappa=(z,\beta,p_1,\dots,p_m)$ such that the $\beta$-evaluation of $X$ on $z$ outputs $1$,
$p_j\in\Pth^{\beta_j}(q_j(z,\beta))$ for every $j$, and the terms $p_1,\dots,p_m$ are pairwise consistent. Its \emph{term} is $p_1\cup\dots\cup p_m$.
An \emph{$h$-certificate}, for $h\in V$, is defined in the same way with $\Pth_h^{\beta_j}$ in place of $\Pth^{\beta_j}$.
We write $D_\Theta(X)$ for the list of the terms of all certificates for $X$, and $D_{\Theta,h}(X)$ for the list of the terms of all $h$-certificates, both in some fixed order.
\end{definition}

\begin{lemma}[The expansion is exact]\label{lem:expansion}
Let $v\in[K]^V$ and $h\in V$.
\begin{enumerate}
\item[\textup{(a)}] $\SAT^{A^v_\Theta}(X)=1$ if and only if $v$ satisfies some term of $D_\Theta(X)$.
\item[\textup{(b)}] $\SAT^{A^{v[h/\bot]}_\Theta}(X)=1$ if and only if $v$ satisfies some term of $D_{\Theta,h}(X)$. No term of $D_{\Theta,h}(X)$ has $h$ in its domain.
\item[\textup{(c)}] Every term of $D_\Theta(X)$ and of $D_{\Theta,h}(X)$ has size at most $m$ times the width of $\Theta$.
\item[\textup{(d)}] If the term of a certificate $\kappa$ does not have $h$ in its domain, then $\kappa$ is an $h$-certificate.
\end{enumerate}
\end{lemma}

\begin{proof}
(a) Let $\kappa=(z,\beta,p_1,\dots,p_m)$ be a certificate whose term is satisfied by $v$. We show by induction on $j$ that in the computation of $X$ on $z$ relative to $A^v_\Theta$ the gate $g_j$ has address $q_j(z,\beta)$ and value $\beta_j$.
The address is right because the earlier oracle gates have the values $\beta_1,\dots,\beta_{j-1}$. Since $v\models p_j$ and $p_j\in\Pth^{\beta_j}(q_j(z,\beta))$, Lemma~\ref{lem:pth}(a) gives $\beta_j=1$ iff $q_j(z,\beta)\in A^v_\Theta$.
Hence the computation coincides with the $\beta$-evaluation and outputs $1$. Conversely, let $X^{A^v_\Theta}(z)=1$, let $\beta$ be the vector of values of the oracle gates in this computation, and let $p_j$ be the unique element of
$\Pth^1(q_j(z,\beta))\cup\Pth^0(q_j(z,\beta))$ satisfied by $v$. By Lemma~\ref{lem:pth}(a), $p_j\in\Pth^{\beta_j}(q_j(z,\beta))$. The $p_j$ are pairwise consistent because $v$ satisfies all of them. So $(z,\beta,p_1,\dots,p_m)$ is a certificate whose term is satisfied by $v$.

(b) The same argument with Lemma~\ref{lem:pth}(b) and the world $v[h/\bot]$.

(c) Each $p_j$ has size at most the width of $\Theta$. (d) is Lemma~\ref{lem:pth}(c), applied to each $p_j$.
\end{proof}

\subsection{The canonical decision tree}

\begin{definition}\label{def:cdt}
An \emph{ordered DNF} over $V$ is a finite list $\varphi=(t_1,\dots,t_\ell)$ of terms over $V$; its \emph{width} is the largest size of a term, and $\varphi(v)=1$ iff $v$ satisfies some $t_i$.
For a restriction $\rho$ of $V$ with free set $V'$, $\varphi|\rho$ is the ordered DNF over $V'$ consisting of the terms $t_i\rst V'$ for those $i$ for which $t_i$ is consistent with $\rho$, in the same order.
Thus $(\varphi|\rho)(v')=\varphi(\rho\circ v')$ for $v'\in[K]^{V'}$.

The \emph{canonical decision tree} $\CDT(\varphi)$ is the tree $C(\emptyset)$, where for a term $\pi$ (the answers received so far) the tree $C(\pi)$ is defined as follows.
If no term of $\varphi$ is consistent with $\pi$, then $C(\pi)$ is a leaf with value $0$. Otherwise let $t$ be the first term of $\varphi$ consistent with $\pi$ and let $S=\dom t\setminus\dom\pi$.
If $S=\emptyset$, then $C(\pi)$ is a leaf with value $1$. If $S\ne\emptyset$, then $C(\pi)$ reads all rows of $S$ in increasing order, whatever the answers,
and below the node reached with answers $\alpha\in[K]^S$ it continues with $C(\pi\cup\alpha)$. The set $S$ is called a \emph{block}.
\end{definition}

The recursion terminates because $\dom\pi$ grows. Note that a block is read completely even if an early answer already contradicts the term $t$.

\begin{lemma}\label{lem:cdt}
Let $\pi$ be a branch of $\CDT(\varphi)$.
\begin{enumerate}
\item[\textup{(a)}] If $\pi$ ends in a leaf with value $1$, then some term $t$ of $\varphi$ satisfies $t\subseteq\pi$.
\item[\textup{(b)}] If $\pi$ ends in a leaf with value $0$, then every term of $\varphi$ is inconsistent with $\pi$.
\item[\textup{(c)}] $\dom\pi$ is a disjoint union of blocks, and $\CDT(\varphi)(v)=\varphi(v)$ for every $v\in[K]^V$.
\end{enumerate}
\end{lemma}

\begin{proof}
(a) and (b) restate the two leaf conditions: in (a) the term $t$ is consistent with $\pi$ and $\dom t\subseteq\dom\pi$. The first part of (c) is clear. For the second let $\pi=\pth(\CDT(\varphi),v)$, so $v\models\pi$.
In case (a), $v\models t$. In case (b), a term satisfied by $v$ would be consistent with $\pi$.
\end{proof}

\begin{lemma}[Stability under the deletion of an unread row]\label{lem:stability}
Let $\Theta$ be a term family over $V$ of reach $M$, and let $X$ be an oracle circuit with fewer than $K$ oracle gates, all of fan-in at most $M$.
Let $\rho$ be a restriction of $V$ with free set $V'$, and let $\mathcal T=\CDT(D_\Theta(X)|\rho)$ and, for $h\in V'$, $\mathcal T_h=\CDT(D_{\Theta,h}(X)|\rho)$. Let $v'\in[K]^{V'}$.
\begin{enumerate}
\item[\textup{(a)}] $\mathcal T(v')=\SAT^{A}(X)$ for $A=A^{\rho\circ v'}_\Theta$.
\item[\textup{(b)}] For $h\in V'$ the tree $\mathcal T_h$ does not read $h$, and $\mathcal T_h(v')=\SAT^{A}(X)$ for $A=A^{\rho\circ v'[h/\bot]}_\Theta$.
\item[\textup{(c)}] If $h\in V'$ is not read by the run of $\mathcal T$ on $v'$, then $\mathcal T_h(v')=\mathcal T(v')$; that is, $\SAT^A(X)$ has the same value for $A=A^{\rho\circ v'[h/\bot]}_\Theta$ and for $A=A^{\rho\circ v'}_\Theta$.
\end{enumerate}
\end{lemma}

\begin{proof}
(a) and (b) follow from Lemma~\ref{lem:cdt}(c), the identity $(\varphi|\rho)(v')=\varphi(\rho\circ v')$ and Lemma~\ref{lem:expansion}(a),(b); note that $\rho\circ(v'[h/\bot])=(\rho\circ v')[h/\bot]$ and that the terms of $D_{\Theta,h}(X)$ do not mention $h$.

(c) Let $\pi=\pth(\mathcal T,v')$, so $h\notin\dom\pi$, and put $v=\rho\circ v'$.

Suppose first that $\mathcal T(v')=1$. By Lemma~\ref{lem:cdt}(a) there is a term $t$ of $D_\Theta(X)$, consistent with $\rho$, with $t\rst V'\subseteq\pi$. Then $t\subseteq\rho\cup\pi$, so $v\models t$, and $h\notin\dom t$ because $h$ is free and not in $\dom\pi$.
By Lemma~\ref{lem:expansion}(d), $t$ is the term of an $h$-certificate, so $t$ occurs in $D_{\Theta,h}(X)$, and Lemma~\ref{lem:expansion}(b) gives $\SAT^{A^{v[h/\bot]}_\Theta}(X)=1$.

Suppose now that $\mathcal T(v')=0$. By Lemma~\ref{lem:cdt}(b) every term of $D_\Theta(X)$ is inconsistent with $\rho\cup\pi$. For every label $c$ the full world $v[h/c]$ satisfies $\rho\cup\pi$, since $h\notin\dom(\rho\cup\pi)$;
hence it satisfies no term of $D_\Theta(X)$, and $\SAT^{A^{v[h/c]}_\Theta}(X)=0$ by Lemma~\ref{lem:expansion}(a). If we had $\SAT^{A^{v[h/\bot]}_\Theta}(X)=1$, Lemma~\ref{lem:transfer} would give a label $c$ with $\SAT^{A^{v[h/c]}_\Theta}(X)=1$,
because $X$ has fewer than $K$ oracle gates. So $\SAT^{A^{v[h/\bot]}_\Theta}(X)=0$.
\end{proof}

\section{Two restriction lemmas}\label{sec:restr}

\begin{definition}\label{def:random}
For $0<\delta<1$, a \emph{$\delta$-random restriction} of $V$ is a random restriction $\rho$ in which, independently for each row $r\in V$, $\rho(r)=*$ with probability $\delta$ and $\rho(r)=c$ with probability $(1-\delta)/K$ for each $c\in[K]$.
\end{definition}

\subsection{The switching lemma over a large alphabet}

The following is H{\aa}stad's switching lemma \cite{Hastad} for variables with $K$ values, in the form in which it follows from Razborov's encoding argument \cite{Razborov,Beame}. The number of terms of the DNF does not enter.

\begin{lemma}[Switching]\label{lem:switch}
Let $\varphi$ be an ordered DNF over $V$ of width at most $w$, where $w\ge1$, let $0<\delta<1$ and $t\ge1$, and let $\rho$ be a $\delta$-random restriction of $V$. Then
\[
   \Pr\bigl[\depth(\CDT(\varphi|\rho))\ge t\bigr]\ \le\ \sum_{r=t}^{t+w-1}\gamma^{\,r},\qquad\text{where }\gamma=\frac{2wK^2\delta}{1-\delta}.
\]
In particular the probability is at most $\frac43\,4^{-t}$ if $\gamma\le\frac14$.
\end{lemma}

\begin{proof}
If $\varphi$ has width $0$, all its terms are empty, so $\CDT(\varphi|\rho)$ is a single leaf for every $\rho$ and there is nothing to prove. In general,
write $\varphi=(t_1,\dots,t_\ell)$. The terms of $\varphi|\rho$ are the restrictions to the free set of the terms of $\varphi$ consistent with $\rho$, in the same order.
Hence, for a term $\pi$ over the free set of $\rho$, the first term of $\varphi|\rho$ consistent with $\pi$ is the restriction of the first term of $\varphi$ consistent with $\rho\cup\pi$.

Call $\rho$ \emph{bad} if $\CDT(\varphi|\rho)$ has a branch of size at least $t$, and for bad $\rho$ let $\pi$ be the first such branch in some fixed order.
By Lemma~\ref{lem:cdt}(c) and the remark above, $\pi=\pi_1\cup\pi_2\cup\cdots$ where, for $j=1,2,\dots$,
\begin{itemize}
\item $T_j$ is the first term of $\varphi$ consistent with $\rho\cup\pi_1\cup\dots\cup\pi_{j-1}$,
\item $S_j=\dom T_j\setminus\dom(\rho\cup\pi_1\cup\dots\cup\pi_{j-1})$ is nonempty, and
\item $\pi_j\in[K]^{S_j}$ is the part of $\pi$ on the block $S_j$.
\end{itemize}
The blocks $S_j$ are pairwise disjoint subsets of the free set of $\rho$, and $|S_j|\le w$. Let $k$ be least with $|S_1|+\dots+|S_k|\ge t$, and let $r=r(\rho)=|S_1|+\dots+|S_k|$. Then $t\le r\le t+w-1$.
Put $\sigma_j=T_j\rst S_j$, the unique assignment to the block $S_j$ that agrees with $T_j$.

We associate with $\rho$ two objects. The first is the restriction $\rho^*$ obtained from $\rho$ by replacing the stars on $S_1\cup\dots\cup S_k$ by the values $\sigma_1,\dots,\sigma_k$; it has exactly $r$ fewer stars than $\rho$.
The second is the sequence $\mathrm{code}(\rho)\in([w]\times\bits\times[K])^r$ that lists, for $j=1,\dots,k$ in turn and for the rows $x$ of $S_j$ in increasing order, the triple $(a,e,c)$ in which
$a$ is the position of $x$ among the rows of $\dom T_j$ in increasing order, $e=1$ iff $x$ is the largest row of $S_j$, and $c=\pi_j(x)$.

\smallskip\noindent\emph{Claim.} A bad restriction $\rho$ is determined by $r(\rho)$, $\rho^*$ and $\mathrm{code}(\rho)$.

\smallskip
To prove the claim, put $\rho^{(j)}=\rho\cup\pi_1\cup\dots\cup\pi_{j-1}\cup\sigma_j\cup\dots\cup\sigma_k$ for $1\le j\le k+1$, regarded as a term; thus $\rho^{(1)}$ is the fixed part of $\rho^*$.
We show that $\rho^{(j)}$ and the code determine $T_j$, $S_j$, $\pi_j$ and $\rho^{(j+1)}$. Every term of $\varphi$ that precedes $T_j$ is inconsistent with $\rho\cup\pi_1\cup\dots\cup\pi_{j-1}$ and therefore with its extension $\rho^{(j)}$.
The term $T_j$ is consistent with $\rho\cup\pi_1\cup\dots\cup\pi_{j-1}$, and its remaining rows are those of $S_j$, where $\rho^{(j)}$ takes the values $\sigma_j=T_j\rst S_j$; so $T_j\subseteq\rho^{(j)}$.
Hence $T_j$ is the first term $t_i$ of $\varphi$ with $t_i\subseteq\rho^{(j)}$, which can be found from $\rho^{(j)}$ alone. The next triples of the code, up to and including the first one with $e=1$, give the positions in $\dom T_j$ of the rows of $S_j$, hence $S_j$,
and the values $\pi_j$. Finally $\rho^{(j+1)}$ is obtained from $\rho^{(j)}$ by replacing the values on $S_j$ by $\pi_j$. After $k$ steps, when the code is exhausted, we know $S_1,\dots,S_k$,
and $\rho$ is obtained from $\rho^*$ by putting stars on $S_1\cup\dots\cup S_k$. This proves the claim.

\smallskip
Since $\rho^*$ arises from $\rho$ by replacing $r$ stars by labels, $\Pr[\rho]=\bigl(\delta\big/\tfrac{1-\delta}{K}\bigr)^r\Pr[\rho^*]$, where $\Pr[\cdot]$ denotes the probability that the random restriction equals the given one.
Let $\mathrm{Bad}_r$ be the set of bad $\rho$ with $r(\rho)=r$. By the claim, for each fixed value of the code the map $\rho\mapsto\rho^*$ is injective on $\mathrm{Bad}_r$, so the corresponding probabilities $\Pr[\rho^*]$ sum to at most $1$.
There are $(2wK)^r$ codes. Therefore
\[
  \Pr[\mathrm{Bad}_r]=\Bigl(\frac{K\delta}{1-\delta}\Bigr)^{r}\sum_{\rho\in\mathrm{Bad}_r}\Pr[\rho^*]\ \le\ \Bigl(\frac{K\delta}{1-\delta}\Bigr)^{r}(2wK)^r=\gamma^r ,
\]
and summing over $t\le r\le t+w-1$ gives the lemma. If $\gamma\le\frac14$, then $\sum_{r\ge t}\gamma^r\le\frac43 4^{-t}$.
\end{proof}

\begin{remark}
The usual formulation truncates the last block so that exactly $t$ variables are recorded. Recording whole blocks instead, at the price of the sum over $r$, avoids the case distinction for a partially recorded block:
in the decoding above every $T_j$ with $j\le k$ is completely satisfied by $\rho^{(j)}$.
\end{remark}

\subsection{Pruning a deep tree}

\begin{definition}\label{def:prune}
Let $\mathcal T$ be a decision tree over $U\subseteq V$ and $\rho$ a restriction of $V$ with free set $V'$. The \emph{pruned tree} $\mathcal T|\rho$ is the decision tree over $U\cap V'$ obtained from $\mathcal T$ by
replacing, as long as possible, a node labelled by a fixed row $r$ with the subtree rooted at its child of index $\rho(r)$. Nodes labelled by free rows are never removed, even if all their subtrees are equal.
\end{definition}

For every $v'\in[K]^{V'}$, by construction,
\begin{equation}\label{eq:prune}
  (\mathcal T|\rho)(v')=\mathcal T(\rho\circ v')\qquad\text{and}\qquad\pth(\mathcal T|\rho,v')=\pth(\mathcal T,\rho\circ v')\rst V' .
\end{equation}

\begin{lemma}[Pruning]\label{lem:prune}
Let $\mathcal T$ be a decision tree over $U\subseteq V$ of depth at most $D$, let $0<\delta<1$, $t\ge 1$, and let $\rho$ be a $\delta$-random restriction of $V$. Then
\[
   \Pr\bigl[\depth(\mathcal T|\rho)\ge t\bigr]\le (DK\delta)^t .
\]
\end{lemma}

\begin{proof}
A \emph{specification} consists of levels $1\le\ell_1<\dots<\ell_t\le D$ and labels $c_1,\dots,c_t\in[K]$; there are at most $\binom Dt K^t\le(DK)^t$ specifications.
A specification and a restriction $\rho$ determine a walk in $\mathcal T$ from the root: at a node at level $\ell$ (the root is at level $1$) labelled $r$, if $\ell=\ell_i$ for some $i$, the walk \emph{requires} $\rho(r)=*$ and moves to the child $c_i$;
otherwise it requires $\rho(r)\neq *$ and moves to the child $\rho(r)$. The walk \emph{succeeds} if it passes level $\ell_t$ with all requirements met.

If $\mathcal T|\rho$ has a branch of size at least $t$, the corresponding root-to-leaf path of $\mathcal T$ passes through at least $t$ nodes labelled by free rows and otherwise follows the values of $\rho$;
taking for $\ell_1,\dots,\ell_t$ the levels of the first $t$ such nodes and for $c_i$ the children chosen there, we get a specification whose walk succeeds.
It therefore suffices to show that for each specification the walk succeeds with probability at most $\delta^t$.

For a node $u$ of $\mathcal T$ and $0\le i\le t$ let $f(u,i)$ be the probability that the walk started at $u$ succeeds when $i$ of the levels $\ell_1,\dots,\ell_t$ lie at or below the level of $u$;
this depends only on the values of $\rho$ on the rows labelling the subtree at $u$. We show $f(u,i)\le\delta^i$ by induction on the height of $u$. For $i=0$ this is trivial, and a leaf has $f(u,i)=0$ for $i\ge 1$.
Let $u$ be labelled $r$. The row $r$ does not label any node below $u$, so $\rho(r)$ is independent of what happens below $u$.
If the level of $u$ is one of the $\ell_i$, then $f(u,i)=\delta\cdot f(u',i-1)\le\delta^i$ for the appropriate child $u'$.
Otherwise $f(u,i)=\sum_{c}\frac{1-\delta}{K}f(u_c,i)\le\delta^i$, where $u_c$ is the child of index $c$.
\end{proof}

\subsection{Many rows stay free}

\begin{lemma}\label{lem:free}
Let $\rho$ be a $\delta$-random restriction of $V$ and $\mu=\delta|V|$. The probability that the free set of $\rho$ has fewer than $\mu/2$ elements is at most $4/\mu$.
\end{lemma}

\begin{proof}
The size of the free set is binomial with mean $\mu$ and variance at most $\mu$. By Chebyshev's inequality it deviates from $\mu$ by at least $\mu/2$ with probability at most $\mu/(\mu/2)^2$.
\end{proof}

\section{One coding layer}\label{sec:batch}

This section contains the heart of the construction. Its input is the following.

\begin{itemize}
\item[(L1)] A set $V$ of free rows and a term family $\Theta$ over $V$ of reach $M$.
\item[(L2)] A finite set $\mathcal P$ of pairs of oracle circuits. Every $P\in\mathcal P$ has size $s_P$ with $s_P\le M$, $s_P\le K$ and $\lambda(s_P)>M$.
\item[(L3)] For every $P\in\mathcal P$ a threshold $t_P\ge 1$.
\end{itemize}
By (S1) the circuits of $P\in\mathcal P$ have fewer than $K$ oracle gates, all of fan-in less than $M$. Hence for every world $w\in\W(V)$ the value
\[
    E_P(w):=E_P^{A^w_\Theta}
\]
is determined by $\Theta$, and the results of Section~\ref{sec:dnf} apply to both circuits of $P$. The slot addresses of $P$ have length $\lambda(s_P)>M$ and are not in the domain of $\Theta$.
The output is a restriction $\rho$ of $V$ and an extension of $\Theta|\rho$ to the slot addresses of the pairs in $\mathcal P$ such that the slot equation holds for all of them in every world.

Trees that do not read a row $h$ will be evaluated on assignments $v$ that are also defined at $h$; the value $v(h)$ is then irrelevant.

\subsection{The first restriction: the trees \texorpdfstring{$F^0_P$ and $G^0_{P,h}$}{F and G}}

\begin{definition}\label{def:good1}
A restriction $\rho_1$ of $V$ with free set $V_1$ is \emph{good of the first kind} if for every $P=(X,Y)\in\mathcal P$ the trees
\[
  \CDT(D_\Theta(X)|\rho_1),\quad \CDT(D_\Theta(Y)|\rho_1),\quad \CDT(D_{\Theta,h}(X)|\rho_1),\quad \CDT(D_{\Theta,h}(Y)|\rho_1)\qquad(h\in V_1)
\]
all have depth less than $t_P$.
\end{definition}

Fix such a $\rho_1$. For $P=(X,Y)\in\mathcal P$ let $F^0_P$ be the tree $\CDT(D_\Theta(X)|\rho_1)\rhd\CDT(D_\Theta(Y)|\rho_1)$ over $V_1$ in which a leaf with pair of values $(a,a')$ is given the value $\max(1-a,a')$.
For $h\in V_1$ let $G^0_{P,h}$ be defined in the same way from $\CDT(D_{\Theta,h}(X)|\rho_1)$ and $\CDT(D_{\Theta,h}(Y)|\rho_1)$; it is a tree over $V_1\setminus\{h\}$.

\begin{lemma}\label{lem:FG0}
Let $P\in\mathcal P$, $v\in[K]^{V_1}$ and $h\in V_1$.
\begin{enumerate}
\item[\textup{(a)}] $F^0_P(v)=E_P(\rho_1\circ v)$ and $G^0_{P,h}(v)=E_P(\rho_1\circ v[h/\bot])$. Both trees have depth at most $2(t_P-1)$, and $G^0_{P,h}$ does not read $h$.
\item[\textup{(b)}] If $h$ is not read by the run of $F^0_P$ on $v$, then $G^0_{P,h}(v)=F^0_P(v)$.
\end{enumerate}
\end{lemma}

\begin{proof}
(a) is Lemma~\ref{lem:stability}(a),(b) applied to $X$ and to $Y$. (b) If $h$ is not read by $F^0_P$ on $v$, it is read neither by $\CDT(D_\Theta(X)|\rho_1)$ nor by $\CDT(D_\Theta(Y)|\rho_1)$ on $v$,
so by Lemma~\ref{lem:stability}(c) both satisfiability tests have the same value in $\rho_1\circ v[h/\bot]$ as in $\rho_1\circ v$.
\end{proof}

In words: deleting a row that $F^0_P$ does not read leaves $E_P$ unchanged. Deleting a row that $F^0_P$ does read may change $E_P$; this is the case that the secondary trees handle.

\subsection{The secondary trees}

\begin{definition}\label{def:J0}
For $P\in\mathcal P$ and $i\in V_1$ the \emph{secondary tree} $J^0_{P,i}$ is the following decision tree over $V_1\setminus\{i\}$, described by its run on $v$.
Rows that have been read are remembered and never read again.
\begin{enumerate}
\item Run $F^0_P$ on $v$ until it either reaches a leaf or reaches a node $\nu$ labelled $i$. In the first case stop with value $0$.
\item In the second case do not read $i$. For each label $c\in[K]$ in turn, run $F^0_P$ from the child of $\nu$ with index $c$ to a leaf.
\item Run $G^0_{P,i}$ on $v$ and stop with its value.
\end{enumerate}
\end{definition}

No node of $F^0_P$ below $\nu$ is labelled $i$, and $G^0_{P,i}$ does not read $i$; so $J^0_{P,i}$ never reads $i$. Its depth is at most $2(t_P-1)(K+2)$:
at most $2(t_P-1)$ rows are read in each of step~1, the $K$ continuations of step~2, and step~3.

\begin{lemma}\label{lem:J0}
Let $P\in\mathcal P$, $i\in V_1$ and $v\in[K]^{V_1}$.
\begin{enumerate}
\item[\textup{(a)}] $J^0_{P,i}(v)=1$ if and only if $i$ is read by the run of $F^0_P$ on $v$ and $G^0_{P,i}(v)=1$.
\item[\textup{(b)}] If $J^0_{P,i}(v)=1$, then $\dom\pth(J^0_{P,i},v)\supseteq\dom\pth(F^0_P,v)\setminus\{i\}$.
\end{enumerate}
\end{lemma}

\begin{proof}
(a) The run of $F^0_P$ on $v$ reads $i$ if and only if step~1 reaches a node labelled $i$, because the two runs coincide up to that node.
(b) If $J^0_{P,i}(v)=1$, step~1 reached a node $\nu$ labelled $i$. The run of $F^0_P$ on $v$ consists of the path to $\nu$, which is read in step~1, and the path from the child of $\nu$ with index $c=v(i)$ to a leaf,
which is read in step~2 for this $c$.
\end{proof}

\subsection{The second restriction}

The paths of the secondary trees are too long to be written into an address. A second restriction shortens them.

\begin{definition}\label{def:good2}
A restriction $\rho_2$ of $V_1$ with free set $V_2$ is \emph{good of the second kind} if $\depth(J^0_{P,i}|\rho_2)<t_P$ for all $P\in\mathcal P$ and $i\in V_1$.
\end{definition}

Fix such a $\rho_2$, let $\rho=\rho_1\rho_2$, and define the pruned trees (Definition~\ref{def:prune})
\[
  F_P=F^0_P|\rho_2,\qquad G_{P,h}=G^0_{P,h}|\rho_2\ \ (h\in V_2),\qquad J_{P,i}=J^0_{P,i}|\rho_2\ \ (i\in V_2).
\]
Secondary trees are kept only for the rows $i$ that are still free.

\begin{lemma}[Pruning facts]\label{lem:pruned}
Let $P\in\mathcal P$, $v\in[K]^{V_2}$ and $h,i\in V_2$.
\begin{enumerate}
\item[\textup{(a)}] $F_P(v)=E_P(\rho\circ v)$ and $G_{P,h}(v)=E_P(\rho\circ v[h/\bot])$. The trees $G_{P,h}$ and $J_{P,h}$ do not read $h$.
\item[\textup{(b)}] If $h$ is not read by the run of $F_P$ on $v$, then $G_{P,h}(v)=F_P(v)$.
\item[\textup{(c)}] $J_{P,i}(v)=1$ if and only if $i$ is read by the run of $F_P$ on $v$ and $G_{P,i}(v)=1$.
\item[\textup{(d)}] If $J_{P,i}(v)=1$, then $\dom\pth(J_{P,i},v)\supseteq\dom\pth(F_P,v)\setminus\{i\}$.
\item[\textup{(e)}] $\depth(F_P)\le 2(t_P-1)$ and $\depth(J_{P,i})\le t_P-1$.
\end{enumerate}
\end{lemma}

\begin{proof}
Let $\hat v=\rho_2\circ v\in[K]^{V_1}$. By \eqref{eq:prune}, each pruned tree has on $v$ the value of the original tree on $\hat v$, and its path on $v$ is the path of the original tree on $\hat v$ restricted to $V_2$.
In particular a row of $V_2$ is read by a pruned tree on $v$ if and only if it is read by the original tree on $\hat v$.
Now (a) follows from Lemma~\ref{lem:FG0}(a), since $\rho_1\circ\hat v=\rho\circ v$ and $\rho_1\circ\hat v[h/\bot]=\rho\circ v[h/\bot]$;
(b) from Lemma~\ref{lem:FG0}(b); (c) from Lemma~\ref{lem:J0}(a); and (d) from Lemma~\ref{lem:J0}(b) by intersecting both sides with $V_2$.
(e) holds because pruning does not increase depth and $\rho_2$ is good.
\end{proof}

\subsection{Markers and the slot equation}

\begin{definition}\label{def:markers}
Let $P\in\mathcal P$. The \emph{marker names} of $P$ are
\begin{itemize}
\item $(\mathrm{prim},\pi)$ for every branch $\pi$ of $F_P$ (a \emph{primary} name), and
\item $(\mathrm{sec},i,\pi)$ for every $i\in V_2$ and every branch $\pi$ of $J_{P,i}$ that ends in a leaf with value $1$ (a \emph{secondary} name).
\end{itemize}
Let $\enc_P$ be an injective map from the marker names of $P$ to $\bits^{W(s_P)}$. A term family $\Theta'$ over $V_2$ of reach at least $\max_{P\in\mathcal P}\lambda(s_P)$ is a \emph{marker extension} if it agrees with $\Theta|\rho$ on all strings of length at most $M$ and,
for every $P\in\mathcal P$,
\begin{align*}
  \Theta'(\slot(P,1,\enc_P(\mathrm{prim},\pi)))&=\pi &&\text{for every branch $\pi$ of $F_P$,}\\
  \Theta'(\slot(P,2,\enc_P(\mathrm{prim},\pi)))&=\pi &&\text{for every branch $\pi$ of $F_P$ ending in a leaf with value $0$,}\\
  \Theta'(\slot(P,1,\enc_P(\mathrm{sec},i,\pi)))&=\pi &&\text{for every secondary name $(\mathrm{sec},i,\pi)$,}
\end{align*}
and $\Theta'(q)=\dead$ for every other slot address $q$ of $P$.
\end{definition}

Thus slot~1 holds one primary marker for every branch of $F_P$ and the secondary markers, and slot~2 holds a primary marker for every branch on which $E_P$ is false.
Whether a marker is present in a world is decided by the term alone.

\begin{theorem}[The slot equation in every world]\label{thm:slot}
Let $\Theta'$ be a marker extension. For every $P\in\mathcal P$ and every world $w\in\W(V_2)$ the slot equation for $P$ holds in $A^w_{\Theta'}$. Moreover:
\begin{enumerate}
\item[\textup{(a)}] every term $\Theta'(q)$, $q$ a slot address of $P$, has size at most $2(t_P-1)$;
\item[\textup{(b)}] in every world, slot~1 of $P$ contains at most $2t_P-1$ strings of $A^w_{\Theta'}$ and slot~2 at most one.
\end{enumerate}
\end{theorem}

\begin{proof}
Fix $P$ and write $F,G_h,J_i$ for $F_P,G_{P,h},J_{P,i}$. Since $E_P$ depends only on strings of length less than $s_P\le M$, where $\Theta'$ agrees with $\Theta|\rho$, Lemma~\ref{lem:restrict-family} gives
$E_P^{A^w_{\Theta'}}=E_P(\rho\circ w)$ for every $w\in\W(V_2)$. By Lemma~\ref{lem:pruned}(a) this equals $F(v)$ if $w=v$ is full, and $G_h(v)$ if $w=v[h/\bot]$.
Recall that the branches of a decision tree are pairwise inconsistent and that a full world $v$ satisfies exactly the branch $\pth(\cdot,v)$.

\smallskip\noindent\emph{Full worlds.} Let $w=v\in[K]^{V_2}$. The primary marker of slot~1 with term $\pth(F,v)$ is in $A^v_{\Theta'}$, so $S_1(P)=1$.
A string of slot~2 is in $A^v_{\Theta'}$ iff it is the primary marker of a branch $\pi$ with value $0$ and $v\models\pi$, that is, $\pi=\pth(F,v)$ and $F(v)=0$.
Hence $S_1(P)=1$ and $S_2(P)=0$ hold together iff $F(v)=1$ iff $E_P(\rho\circ v)=1$.

\smallskip\noindent\emph{Deletions.} Let $w=v[h/\bot]$ with $v\in[K]^{V_2}$ and $h\in V_2$. By \eqref{eq:delsat}, a marker with term $\pi$ is in $A^w_{\Theta'}$ iff $h\notin\dom\pi$ and $v\models\pi$.
For primary markers, $v\models\pi$ means $\pi=\pth(F,v)$. We distinguish two cases.

\emph{Case A: $h$ is not read by the run of $F$ on $v$.} Then the primary marker of slot~1 with term $\pth(F,v)$ is present, so $S_1(P)=1$; and $S_2(P)=1$ iff $F(v)=0$, as for full worlds.
Hence the right-hand side of (SE) holds iff $F(v)=1$. By Lemma~\ref{lem:pruned}(b), $F(v)=G_h(v)=E_P(\rho\circ w)$.

\emph{Case B: $h$ is read by the run of $F$ on $v$.} Then $h\in\dom\pth(F,v)$ and no primary marker is present; in particular $S_2(P)=0$.
A secondary marker $(\mathrm{sec},i,\pi)$ is present iff $h\notin\dom\pi$ and $v\models\pi$; since $\pi$ is a branch of $J_i$ with value $1$, the latter means $\pi=\pth(J_i,v)$ and $J_i(v)=1$.
For $i=h$: $J_h$ does not read $h$, so the marker $(\mathrm{sec},h,\pth(J_h,v))$ is present iff $J_h(v)=1$, which by Lemma~\ref{lem:pruned}(c) and the assumption of Case~B holds iff $G_h(v)=1$.
For $i\ne h$: if $J_i(v)=1$, then by Lemma~\ref{lem:pruned}(d) the domain of $\pth(J_i,v)$ contains $\dom\pth(F,v)\setminus\{i\}$, which contains $h$; so the marker is not present.
Hence $S_1(P)=1$ iff $G_h(v)=1$, and the right-hand side of (SE) holds iff $G_h(v)=1$ iff $E_P(\rho\circ w)=1$.

\smallskip\noindent\emph{The bounds.} (a) follows from Lemma~\ref{lem:pruned}(e). For (b), in a full world $v$ slot~1 contains the primary marker of $\pth(F,v)$ and, for each $i\in V_2$, at most the secondary marker with term $\pth(J_i,v)$,
and only if $J_i(v)=1$, which by Lemma~\ref{lem:pruned}(c) requires $i\in\dom\pth(F,v)$. This gives at most $1+2(t_P-1)$ strings. Slot~2 contains at most the primary marker of $\pth(F,v)$.
By Lemma~\ref{lem:onelabel}(a) the strings present in a deletion $v[h/\bot]$ are also present in $v$.
\end{proof}

\begin{remark}\label{rem:why}
The proof shows what each ingredient is for. A secondary marker for $i$ is needed only in deletions of $i$, where it is never destroyed because $J_i$ does not read $i$.
It must not be present in a deletion of another row $h$ read by $F$, because there slot~1 has to reflect $G_h$ and not $G_i$; this is guaranteed by step~2 of Definition~\ref{def:J0}, which makes $J_i$ read the whole path of $F$.
In deletions of rows not read by $F$, and in full worlds, slot~1 is nonempty anyway and additional secondary markers do no harm.
\end{remark}

\section{A stage}\label{sec:stage}

\subsection{Parameters}

For an integer $n\ge 16$ put
\begin{gather*}
  b=\Bigl\lfloor\frac{n}{64\lceil\log(n+2)\rceil}\Bigr\rfloor,\qquad K=2^b,\qquad \delta=K^{-4},\qquad T=2^{\lfloor b/128\rfloor},\\
  a=\min\{j\ge1:\ n^{8^j}\ge T\},\qquad N=n^{8^a},
\end{gather*}
and $M_j=n^{8^j}$ for $0\le j\le a$, so that $M_0=n$ and $M_a=N$. Further let $R=2^{\,n-(4b+1)(2a+1)}$. We call $n$ \emph{admissible} if
\begin{equation}\label{eq:adm}
   T>n^8\qquad\text{and}\qquad(4b+1)(2a+1)\le n/4 .
\end{equation}

\begin{lemma}\label{lem:arith}
All sufficiently large $n$ are admissible. If $n$ is admissible, then $a\ge 2$, $b\ge 4224$,
\[
   n^8<T\le N<T^8\le K^{1/16}\qquad\text{and}\qquad R\ge 2^{3n/4}.
\]
\end{lemma}

\begin{proof}
Since $b\ge n/(64\lceil\log(n+2)\rceil)-1$, we have $\lfloor b/128\rfloor>8\log n$ for large $n$, that is, $T>n^8$.
By minimality of $a$, $n^{8^{a-1}}<T\le 2^{b}\le 2^n$ whenever $a\ge2$, so $8^{a-1}<n$ and $a<1+\frac13\log n\le\log n$; this bound on $a$ holds trivially if $a=1$.
Also $4b+1\le n/(16\log n)+1$. Hence $(4b+1)(2a+1)\le(n/(16\log n)+1)\cdot 3\log n=3n/16+3\log n\le n/4$ for large $n$.

Let $n$ be admissible. $T>n^8$ gives $a\ge 2$ and $\lfloor b/128\rfloor>8\log n\ge 32$, so $b\ge 33\cdot128=4224$. $T\le N$ holds by definition of $a$, and $N=(n^{8^{a-1}})^8<T^8$ by minimality of $a$.
Finally $T^8=2^{8\lfloor b/128\rfloor}\le 2^{b/16}$, and $R\ge 2^{3n/4}$ is the second part of \eqref{eq:adm}.
\end{proof}

\subsection{Layout}

A stage is given an integer $N^-\ge 0$ and an oracle $A^-\subseteq\bits^{\le N^-}$ (the part of the final oracle fixed by earlier stages), and an admissible $n>N^-$.
It determines the final oracle on all strings of length in $(N^-,N]$. These strings are classified as follows.
\begin{itemize}
\item \emph{Active cells}: the cells $\cell(x,y)$ of the table of size $n$. Their length $2n+1$ lies in $(N^-,n^8]$.
\item \emph{Inactive cells}: the cells of length in $(N^-,N]$ of tables of sizes $n'\ne n$. For these we use the \emph{canonical rule}: $\cell(x,y)$ is in the oracle iff $y=0^{n'}$.
\item \emph{Constant slots}: slot addresses of pairs $P$ with $N^-<\lambda(s_P)\le n^8$.
\item \emph{Layer $j$}, for $1\le j\le a-1$: slot addresses of the pairs in
$\mathcal P_j=\{P:\ M_j<\lambda(s_P)\le M_{j+1}\}$.
\item All remaining strings are not in the oracle.
\end{itemize}
A pair $P\in\mathcal P_j$ has $n^{8^{j-1}}<s_P+2\le n^{8^j}$, hence
\begin{equation}\label{eq:layer}
    n-1\le s_P\le M_j-2,\qquad \lambda(s_P)>M_j,\qquad (s_P+2)^2\le N^{1/4},\qquad s_P<K .
\end{equation}
So by (S1) the pairs of layer $j$ ask only about strings of length less than $M_j$: frozen strings, cells, constant slots, and slots of the layers below $j$.
The pairs with constant slots have $s_P\le n-2$ and cannot ask about active cells at all.

\paragraph{The initial family.} Let $V_0=\bits^n$. The term family $\Theta_0$ over $V_0$ of reach $M_1=n^8$ is defined by recursion on the length of the string $q$:
\begin{itemize}
\item if $|q|\le N^-$, then $\Theta_0(q)=\emptyset$ (the empty term) if $q\in A^-$ and $\Theta_0(q)=\dead$ otherwise;
\item $\Theta_0(\cell(x,0^{n-b}c))=\{x\mapsto c\}$ for $x\in\bits^n$ and $c\in[K]$, and all other active cells are dead;
\item an inactive cell $\cell(x,y)$ of length greater than $N^-$ has the empty term if $y=0^{|x|}$ and is dead otherwise;
\item for a pair $P$ with $N^-<\lambda(s_P)\le n^8$: by the remark above and by recursion, every string that $P$ can ask about has the empty term or is dead, so $E_P(w)$ has the same value $e_P$ for all worlds $w$.
Put $\Theta_0(\slot(P,1,0^{W(s_P)}))=\emptyset$; put $\Theta_0(\slot(P,2,0^{W(s_P)}))=\emptyset$ if $e_P=0$ and $\dead$ if $e_P=1$; all other slot addresses of $P$ are dead;
\item all other strings are dead.
\end{itemize}

\paragraph{Witness encoding.} For the stage with parameter $n$ and a pair $P$ of size $s\ge n-1$ we encode marker names as follows.
For a term $\pi$ with $\dom\pi=\{r_1<\dots<r_k\}$ let $\mathrm{list}(\pi)=1^k0\,r_1c_1\cdots r_kc_k$, where each row is written with $n$ bits and each label $c_j=\pi(r_j)$ with $b$ bits. Put
\[
   \enc_P(\mathrm{prim},\pi)=0\,0^n\,\mathrm{list}(\pi)\,0^*,\qquad \enc_P(\mathrm{sec},i,\pi)=1\,i\,\mathrm{list}(\pi)\,0^*,
\]
padded with zeros to length $W(s)$.

\begin{lemma}\label{lem:fits}
If $s\ge n-1$ and $|\pi|\le 2(s+2)^2-2$, the strings above have length at most $W(s)$ before padding, and $\enc_P$ is injective on such marker names. Moreover $\enc_P(\mathrm{prim},\emptyset)=0^{W(s)}$.
\end{lemma}

\begin{proof}
Let $\mu=s+2\ge n+1$ and $k=|\pi|\le 2\mu^2-2$. The unpadded length is $1+n+(k+1)+k(n+b)\le \mu+1+k(2\mu-1)\le 4\mu^3\le\mu^8-\mu=W(s)$, using $b\le n\le\mu-1$ and $\mu\ge 2$.
The fields have widths determined by $n$, $b$ and the unary number $k$, so the name can be recovered from the padded string.
\end{proof}

\subsection{The layers}

\begin{lemma}[Good restrictions exist]\label{lem:goodexist}
Let $n$ be admissible, $1\le j\le a-1$, and let $\Theta$ be a term family over $V\subseteq\bits^n$ of reach $M_j$ and width at most $2N^{1/4}$, with $|V|\ge 4R/\delta^2$. Put $t_P=(s_P+2)^2$ for $P\in\mathcal P_j$.
Then conditions \textup{(L1)--(L3)} of Section~\ref{sec:batch} hold for $(V,\Theta,\mathcal P_j)$, there is a restriction $\rho_1$ of $V$ that is good of the first kind and has a free set $V_1$ with $|V_1|\ge\delta|V|/2$,
and for every such $\rho_1$ there is a restriction $\rho_2$ of $V_1$ that is good of the second kind and has a free set $V_2$ with $|V_2|\ge\delta|V_1|/2$.
\end{lemma}

\begin{proof}
(L2) is \eqref{eq:layer}. Let $\rho_1$ be a $\delta$-random restriction of $V$. For $P=(X,Y)\in\mathcal P_j$ the circuits have fewer than $s_P\le N^{1/8}$ oracle gates, so by Lemma~\ref{lem:expansion}(c) the DNFs
$D_\Theta(X),D_\Theta(Y),D_{\Theta,h}(X),D_{\Theta,h}(Y)$ have width at most $w=2N^{3/8}$. With $N\le K^{1/16}$ and $K\ge 32$ (Lemma~\ref{lem:arith}),
\[
   \gamma=\frac{2wK^2\delta}{1-\delta}\le 8N^{3/8}K^{-2}\le 8K^{-1}\le\tfrac14 .
\]
The DNFs $D_\Theta(X)$, $D_\Theta(Y)$, $D_{\Theta,h}(X)$ and $D_{\Theta,h}(Y)$, for $h\in V$, do not depend on $\rho_1$, and the trees of Definition~\ref{def:good1} are the canonical trees of their restrictions for $h$ in the random set $V_1\subseteq V$.
So it suffices to bound, for each of these $2(1+|V|)\le 2^{n+2}$ fixed DNFs, the probability that the canonical tree of its restriction has depth at least $t_P$. By Lemma~\ref{lem:switch} this probability is at most $\frac43 4^{-t_P}$.
There are at most $2^s$ pairs of size $s$, and $s\ge n-1$ for all pairs of $\mathcal P_j$. So the probability that $\rho_1$ is not good is at most
\[
   \sum_{s\ge n-1}2^s\cdot2^{n+2}\cdot\tfrac43\,4^{-(s+2)^2}\le\sum_{\mu\ge n+1}2^{2\mu-2\mu^2}\le\sum_{\mu\ge n+1}2^{-2\mu}\le 2^{-2n},
\]
where $\mu=s+2$ and we used $s+n+3\le 2\mu$. By Lemma~\ref{lem:free} the free set is smaller than $\delta|V|/2$ with probability at most $4/(\delta|V|)\le\delta/R\le 2^{-3n/4}$ (Lemma~\ref{lem:arith}). The two probabilities sum to less than $1$.

Now let $\rho_2$ be a $\delta$-random restriction of $V_1$. The tree $J^0_{P,i}$ has depth at most $D=2t_P(K+2)\le 4t_PK$, and $DK\delta\le 4t_PK^{-2}\le 4N^{1/4}K^{-2}\le\frac14$.
By Lemma~\ref{lem:prune}, $\depth(J^0_{P,i}|\rho_2)\ge t_P$ with probability at most $4^{-t_P}$. Summing over at most $2^s$ pairs of each size $s\ge n-1$ and at most $2^n$ rows $i$ gives at most $2^{-2n}$ as before,
and the free set is smaller than $\delta|V_1|/2$ with probability at most $4/(\delta|V_1|)\le 2/R\le 2^{1-3n/4}$, since $\delta|V_1|\ge\delta^2|V|/2\ge 2R$.
\end{proof}

\paragraph{The construction of the layers.} For $j=1,\dots,a-1$, given $V_{j-1}$ and $\Theta_{j-1}$ of reach $M_j$, choose $\rho^{(j)}_1$ and $\rho^{(j)}_2$ as in Lemma~\ref{lem:goodexist}, let $V_j$ be the free set of $\rho^{(j)}=\rho^{(j)}_1\rho^{(j)}_2$,
and let $\Theta_j$ be the term family over $V_j$ of reach $M_{j+1}$ which is the marker extension of $\Theta_{j-1}|\rho^{(j)}$ for $\mathcal P_j$ (Definition~\ref{def:markers}, with the encoding $\enc_P$ above),
in which inactive cells of length in $(M_j,M_{j+1}]$ follow the canonical rule and all other strings of these lengths are dead.
The encoding is applicable by Lemma~\ref{lem:fits} and Theorem~\ref{thm:slot}(a).

\begin{lemma}[Stage invariant]\label{lem:inv}
Let $n$ be admissible. For $0\le j\le a-1$ the set $V_j$ and the family $\Theta_j$ are well defined, and:
\begin{enumerate}
\item[\textup{(I1)}] $|V_j|\ge 2^n(\delta/2)^{2j}$.
\item[\textup{(I2)}] $\Theta_j$ has width at most $2N^{1/4}$.
\item[\textup{(I3)}] For every world $w\in\W(V_j)$: $A^w_{\Theta_j}$ contains the same strings of length at most $N^-$ as $A^-$; inactive cells follow the canonical rule;
and in the table of size $n$ every row carries exactly one mark, except that row $h$ is empty if $w$ is a deletion of $h$.
\item[\textup{(I4)}] For every world $w\in\W(V_j)$ and every pair $P$ with $N^-<\lambda(s_P)\le M_{j+1}$ the slot equation for $P$ holds in $A^w_{\Theta_j}$,
slot~1 of $P$ contains at most $2(s_P+2)^2$ strings of $A^w_{\Theta_j}$, and slot~2 at most one.
\end{enumerate}
\end{lemma}

\begin{proof}
For $j=0$: (I1) and (I2) are clear, and (I3) holds by the definition of $\Theta_0$: in the world $w$ the cell $\cell(x,0^{n-b}c)$ is present iff $w(x)=c$.
For (I4), let $N^-<\lambda(s_P)\le n^8$. Then $E_P=e_P$ in every world, slot~1 contains exactly one string, and slot~2 contains one string iff $e_P=0$; so (SE) holds.

Let $j\ge1$ and assume the statement for $j-1$. By (I1) for $j-1\le a-2$ and since $R=2^n(\delta/2)^{2a+1}$, we have $|V_{j-1}|\ge 2^n(\delta/2)^{2a-4}=R\,(2/\delta)^5\ge 4R/\delta^2$.
So Lemma~\ref{lem:goodexist} applies, $V_j$ and $\Theta_j$ are well defined, and (I1) follows.
(I2) follows from Theorem~\ref{thm:slot}(a) and \eqref{eq:layer}, since restricting a family does not increase its width.
By Lemma~\ref{lem:restrict-family}, for every $w\in\W(V_j)$ the oracle $A^w_{\Theta_j}$ agrees with $A^{\rho^{(j)}\circ w}_{\Theta_{j-1}}$ on strings of length at most $M_j$, and $\rho^{(j)}\circ w$ is a world over $V_{j-1}$,
which is a deletion of $h$ iff $w$ is. This gives (I3), and (I4) for the pairs with $\lambda(s_P)\le M_j$, because the slot equation for such a pair involves only strings of length at most $M_j$.
For the pairs in $\mathcal P_j$, (I4) is Theorem~\ref{thm:slot}.
\end{proof}

\subsection{The final restriction}

Let $\mathcal X$ be the set of oracle circuits $X$ of size $|\langle X\rangle|\le T$. By (S1) and Lemma~\ref{lem:arith} such a circuit has fewer than $T<K$ oracle gates, of fan-in less than $T\le N$.

\begin{proposition}[Outcome of a stage]\label{prop:stage}
Let $n>N^-$ be admissible. There are a set $V\subseteq\bits^n$ with $|V|\ge 2^{3n/4}$ and a term family $\Theta$ over $V$ of reach $N$ and width at most $2N^{1/4}$ such that:
\begin{enumerate}
\item[\textup{(F1)}] \textup{(I3)} and \textup{(I4)} hold for $\Theta$, $V$ and all pairs $P$ with $N^-<\lambda(s_P)\le N$.
\item[\textup{(F2)}] For every $X\in\mathcal X$ there is a decision tree $\mathcal T_X$ over $V$ of depth less than $N$ such that for all $v\in[K]^V$: $\mathcal T_X(v)=\SAT^{A^v_\Theta}(X)$,
and if $h\in V$ is not read by the run of $\mathcal T_X$ on $v$, then $\SAT^{A^{v[h/\bot]}_\Theta}(X)=\SAT^{A^v_\Theta}(X)$.
\end{enumerate}
\end{proposition}

\begin{proof}
Let $V_{a-1},\Theta_{a-1}$ be as in Lemma~\ref{lem:inv}; the reach of $\Theta_{a-1}$ is $M_a=N$. For $X\in\mathcal X$ the DNF $D_{\Theta_{a-1}}(X)$ has width at most $T\cdot2N^{1/4}\le 2N^{5/4}$, and
$\gamma\le 8N^{5/4}K^{-2}\le\frac14$. Let $\rho$ be a $\delta$-random restriction of $V_{a-1}$. By Lemma~\ref{lem:switch} with $t=N$, the probability that $\CDT(D_{\Theta_{a-1}}(X)|\rho)$ has depth at least $N$ for some $X\in\mathcal X$
is at most $2^{T+1}\cdot\frac43 4^{-N}<\frac12$, because $T\le N$. By (I1), $\delta|V_{a-1}|\ge 2\cdot2^n(\delta/2)^{2a-1}\ge 2R$, so by Lemma~\ref{lem:free} the free set has fewer than $\delta|V_{a-1}|/2$ elements with probability at most $2/R<\frac12$.
Fix a restriction $\rho$ for which neither event occurs, let $V$ be its free set and $\Theta=\Theta_{a-1}|\rho$. Then $|V|\ge 2^n(\delta/2)^{2a-1}\ge R\ge 2^{3n/4}$.
(F1) follows from Lemma~\ref{lem:inv} and Lemma~\ref{lem:restrict-family} as in the proof of Lemma~\ref{lem:inv}. For (F2) let $\mathcal T_X=\CDT(D_{\Theta_{a-1}}(X)|\rho)$ and apply Lemma~\ref{lem:stability}(a),(c)
together with $A^w_\Theta=A^{\rho\circ w}_{\Theta_{a-1}}$.
\end{proof}

A stage therefore uses $2(a-1)+1$ restrictions, each of which keeps at least the fraction $\delta/2=2^{-(4b+1)}$ of the free rows.

\section{The oracle}\label{sec:oracle}

\subsection{Requirements}

The final choice of a stage, between the worlds over the set $V$ of Proposition~\ref{prop:stage}, is used to meet one requirement. There are two types.
All polynomials in this section have nonnegative integer coefficients, so they are nondecreasing; every polynomial bound can be replaced by such a polynomial.

\paragraph{Type $\Pi$.} A requirement of type $\Pi$ is a pair $(D,p)$ of a deterministic oracle machine $D$ and a polynomial $p$.
The machine is clocked: on an input of length $\ell$ it rejects if it has not halted after $p(\ell)$ steps. Its test on $1^n$ relative to $A$ is
\[
   \Pi^A_{D,p}(1^n)=1\iff\forall u\in\bits^{p(n)}\ \exists v\in\bits^{p(n)}\ D^A\text{ accepts }(1^n,u,v).
\]
By Fact~\ref{fact:cl} there are a polynomial $q$ and oracle circuits $X_{n,u}$ of size at most $q(n)$, not depending on $A$, with $\SAT^A(X_{n,u})=1$ iff $D^A$ accepts $(1^n,u,v)$ for some $v\in\bits^{p(n)}$.
The requirement \emph{fits} $n$ if $q(n)\le T(n)$. A unary language is in $\Pii2$ iff it is $\{1^n:\Pi^A_{D,p}(1^n)=1\}$ for some requirement $(D,p)$.

\paragraph{Type $Q$.} For distinct rows $x,y\in\bits^n$ let $P_{x,y}=(X_x,Y_y)$, where $X_x$ has $n$ input bits $z$ and a single oracle gate with address $\cell(x,z)$, and $Y_y$ has $n-1$ input bits $z$ and a single oracle gate with address $\cell(y,z1)$;
the bits of $x$ and $y$ are constants of the circuits. Let $r$ be a polynomial with $|\langle P_{x,y}\rangle|\le r(n)$.
A requirement of type $Q$ is a pair $(M,p)$ of a deterministic oracle machine $M$ with two oracles and a polynomial $p$.
It is run with first oracle $A$ and second oracle $\SAT^A$, and it is modified syntactically: on an input of length $\ell$ it rejects if it has not halted after $p(\ell)$ steps,
and every query to the second oracle after the first one is answered $0$. So every run makes at most one query to $\SAT^A$ that matters,
and a machine that runs in time $p$ and makes at most one query to its second oracle is not affected by the modification.
The requirement \emph{fits} $n$ if $p(r(n))\le T(n)$.

\smallskip
Since $T(n)=2^{\lfloor b/128\rfloor}$ grows faster than every polynomial, every requirement fits all sufficiently large $n$.

\begin{lemma}[Meeting a requirement of type $\Pi$]\label{lem:reqPi}
Let $n$ be admissible, let $V,\Theta$ be as in Proposition~\ref{prop:stage}, and let $(D,p)$ fit $n$. Then there is a world $w\in\W(V)$ such that, for $A=A^w_\Theta$,
\[
   \Pi^{A}_{D,p}(1^n)=1\iff 1^n\notin L^{A}.
\]
\end{lemma}

\begin{proof}
Fix any $v\in[K]^V$. By (I3) no row of the table of size $n$ is empty in $A^v_\Theta$, so $1^n\notin L^{A^v_\Theta}$. If $\Pi^{A^v_\Theta}_{D,p}(1^n)=1$, take $w=v$.
Otherwise $\Pi^{A^v_\Theta}_{D,p}(1^n)=0$, so there is $u$ with $\SAT^{A^v_\Theta}(X_{n,u})=0$. The circuit $X_{n,u}$ belongs to $\mathcal X$ because the requirement fits $n$. The run of $\mathcal T_{X_{n,u}}$ on $v$ reads fewer than $N$ rows, and
$|V|\ge 2^{3n/4}>N$, since $N\le K^{1/16}\le 2^{n/16}$. Choose $h\in V$ not read by this run and let $w=v[h/\bot]$. By (F2), $\SAT^{A^w_\Theta}(X_{n,u})=0$, so $\Pi^{A^w_\Theta}_{D,p}(1^n)=0$,
while row $h$ is empty in $A^w_\Theta$ by (I3), so $1^n\in L^{A^w_\Theta}$.
\end{proof}

The order of the choices matters: the trees $\mathcal T_X$ are fixed before the string $u$ is chosen, and the row $h$ is chosen after $u$.

\begin{lemma}[Meeting a requirement of type $Q$]\label{lem:reqQ}
Let $n$ be admissible, let $V,\Theta$ be as in Proposition~\ref{prop:stage}, and let $(M,p)$ fit $n$. Then there are distinct $x,y\in V$ and a world $w\in\W(V)$ such that, for $A=A^w_\Theta$,
the machine $M$ with oracles $A$ and $\SAT^A$ accepts $\langle P_{x,y}\rangle$ if and only if $E^{A}_{P_{x,y}}=0$.
\end{lemma}

\begin{proof}
Let $\tau=p(r(n))\le T$. Since $|\langle P_{x,y}\rangle|\le r(n)$ and $p$ is nondecreasing, $M$ runs for at most $\tau$ steps on $\langle P_{x,y}\rangle$. Fix distinct $x,y\in V$ and $v_0\in[K]^V$. For $\alpha,\beta\in[K]\cup\{\bot\}$, not both $\bot$, let $w(\alpha,\beta)$ be the world that agrees with $v_0$ outside $\{x,y\}$ and takes the values $\alpha$ at $x$ and $\beta$ at $y$,
and let $A(\alpha,\beta)$ be its oracle. A label is \emph{odd} if its last bit is $1$. By (I3), $\SAT^{A(\alpha,\beta)}(X_x)=1$ iff $\alpha\ne\bot$, and $\SAT^{A(\alpha,\beta)}(Y_y)=1$ iff $\beta$ is an odd label. Hence, writing $E(\alpha,\beta)$ for $E_{P_{x,y}}^{A(\alpha,\beta)}$,
\begin{equation}\label{eq:truth}
   E(\bot,\beta)=1,\qquad E(\alpha,\bot)=0,\qquad E(\alpha,\beta)=1\iff\beta\text{ is odd}\qquad(\alpha,\beta\in[K]).
\end{equation}

Call a string $q$ of length at most $N$ \emph{sensitive} if $\Theta(q)\ne\dead$, $\dom\Theta(q)$ meets $\{x,y\}$, and $v_0$ agrees with $\Theta(q)$ outside $\{x,y\}$.
A string that is not sensitive belongs either to all of the oracles $A(\alpha,\beta)$ or to none of them. For a sensitive $q$ let $\mathrm{ex}(q)=(x,\Theta(q)(x))$ if $x\in\dom\Theta(q)$, and $\mathrm{ex}(q)=(y,\Theta(q)(y))$ otherwise.
Then
\begin{equation}\label{eq:ex}
   q\notin A(\alpha,\beta)\quad\text{whenever}\quad \mathrm{ex}(q)=(x,c),\ \alpha\ne c\quad\text{or}\quad\mathrm{ex}(q)=(y,c),\ \beta\neq c .
\end{equation}
(In the second case $x\notin\dom\Theta(q)$, so the value $\alpha$ is irrelevant; $\alpha$ or $\beta$ may be $\bot$.)

Consider the \emph{reference runs} of $M$ on $\langle P_{x,y}\rangle$: queries $q$ to the first oracle are answered $1$ if $q$ is not sensitive and belongs to all $A(\alpha,\beta)$, and $0$ otherwise;
if $M$ queries its second oracle, with a string $\langle Z\rangle$, both answers $\varepsilon\in\bits$ are followed
(if the queried string is not the encoding of a circuit, read $\SAT^{A}(Z)=0$ for every oracle $A$ in what follows). Let $o_\varepsilon$ be the output when the answer is $\varepsilon$ (and $o_0=o_1$ the output if no such query is made).
All queried strings have length at most $\tau\le N$. Let $Q$ be the set of sensitive strings queried in the reference runs, so $|Q|\le2\tau$, and let
\[
   D_x=[K]\setminus\{c:(x,c)\in\mathrm{ex}(Q)\},\qquad D_y=[K]\setminus\{c:(y,c)\in\mathrm{ex}(Q)\}.
\]
By \eqref{eq:ex}, for $\alpha\in D_x\cup\{\bot\}$ and $\beta\in D_y\cup\{\bot\}$, not both $\bot$, the actual run of $M$ relative to $A(\alpha,\beta)$ coincides with a reference run:
it queries the same $\langle Z\rangle$ and outputs $o_\varepsilon$ for $\varepsilon=\SAT^{A(\alpha,\beta)}(Z)$. The circuit $Z$ has size at most $\tau$, hence fewer than $\tau<K$ oracle gates, of fan-in less than $N$.
Since $\tau\le T\le K^{1/128}$ and $K\ge 2^{4224}$, we have $K>6\tau$; so $|D_x|>\tau$, and $D_y$ contains an even label and more than $\tau$ odd labels.

\emph{Case 1: $o_0=o_1$.} For $\alpha\in D_x$ and $\beta\in D_y$ the machine gives the same output relative to $A(\bot,\beta)$ and $A(\alpha,\bot)$, but $E(\bot,\beta)\neq E(\alpha,\bot)$ by \eqref{eq:truth}. One of the two worlds is as required.

\emph{Case 2: $o_1=1$, $o_0=0$.} Choose an even $\beta\in D_y$. If $\SAT^{A(\bot,\beta)}(Z)=0$, then $M$ rejects relative to $A(\bot,\beta)$ although $E(\bot,\beta)=1$.
Otherwise, by Lemma~\ref{lem:transfer}, $\SAT^{A(c,\beta)}(Z)=1$ for all but at most $\tau$ labels $c$, hence for some $c\in D_x$. Then $M$ accepts relative to $A(c,\beta)$ although $E(c,\beta)=0$.

\emph{Case 3: $o_1=0$, $o_0=1$.} Choose $\alpha\in D_x$. If $\SAT^{A(\alpha,\bot)}(Z)=0$, then $M$ accepts relative to $A(\alpha,\bot)$ although $E(\alpha,\bot)=0$.
Otherwise, by Lemma~\ref{lem:transfer}, $\SAT^{A(\alpha,c)}(Z)=1$ for all but at most $\tau$ labels $c$, hence for some odd $c\in D_y$. Then $M$ rejects relative to $A(\alpha,c)$ although $E(\alpha,c)=1$.
\end{proof}

\subsection{Definition of \texorpdfstring{$A$}{A}}

Fix an enumeration $\mathcal R_1,\mathcal R_2,\dots$ of all requirements of both types. Let $N_0=0$ and $A_0=\emptyset$. At stage $e\ge1$:
\begin{enumerate}
\item let $n_e$ be the least admissible $n>N_{e-1}$ that $\mathcal R_e$ fits;
\item carry out the stage of Section~\ref{sec:stage} with $N^-=N_{e-1}$, $A^-=A_{e-1}$ and $n=n_e$, taking at each choice the first restriction, in a fixed order, that has the required properties; let $V,\Theta$ be the outcome;
\item let $w_e$ be the first world in $\W(V)$ as in Lemma~\ref{lem:reqPi} or Lemma~\ref{lem:reqQ}, according to the type of $\mathcal R_e$;
\item put $N_e=N(n_e)$ and $A_e=A^{w_e}_\Theta$.
\end{enumerate}
By (I3), $A_e$ and $A_{e-1}$ contain the same strings of length at most $N_{e-1}$. Let $A=\bigcup_eA_e$; then $A$ and $A_e$ contain the same strings of length at most $N_e$.

\begin{theorem}\label{thm:A}
The oracle $A$ is recursive, and:
\begin{enumerate}
\item[\textup{(a)}] the slot equation holds in $A$ for every pair $P$; slot~1 of a pair of size $s$ contains at most $2(s+2)^2$ strings of $A$ and slot~2 at most one;
\item[\textup{(b)}] every table has at most one empty row in $A$;
\item[\textup{(c)}] $L^A\notin\Pii2$;
\item[\textup{(d)}] for every requirement $(M,p)$ of type $Q$ there is a pair $P$ such that $M$ with oracles $A$ and $\SAT^A$ accepts $\langle P\rangle$ if and only if $E_P^A=0$.
\end{enumerate}
\end{theorem}

\begin{proof}
Every step of a stage is a search through a finite set for an object with a decidable property, and the objects exist by Lemma~\ref{lem:arith}, Proposition~\ref{prop:stage} and Lemmas~\ref{lem:reqPi} and~\ref{lem:reqQ}.
To decide whether $q\in A$, carry out the stages until $N_e\ge|q|$.

(a) Let $e$ be the stage with $N_{e-1}<\lambda(s_P)\le N_e$. By (F1) the statements hold in $A_e$. They involve only strings of length at most $\lambda(s_P)$, and $A$ agrees with $A_e$ on these.
(b) follows from (I3) in the same way.

(c) Suppose $L^A=\{1^n:\Pi^A_{D,p}(1^n)=1\}$ and let $(D,p)=\mathcal R_e$, $n=n_e$. The value of $\Pi^A_{D,p}(1^n)$ is determined by the values $\SAT^A(X_{n,u})$, which depend only on strings of length less than $T(n)\le N_e$;
and whether $1^n\in L^A$ depends on strings of length $2n+1\le N_e$. So both have the same values for $A$ as for $A_e$, and these differ by the choice of $w_e$.

(d) Let $(M,p)=\mathcal R_e$ and $P=P_{x,y}$ as in Lemma~\ref{lem:reqQ}. The run of $M$ on $\langle P\rangle$ queries only strings of length at most $T(n_e)\le N_e$ and a circuit whose oracle gates have fan-in less than $N_e$,
so it is the same for $A$ as for $A_e$; and $E_P^A=E_P^{A_e}$.
\end{proof}

\section{Consequences}\label{sec:cons}

In this section we derive Theorem~\ref{thm:main} from Theorem~\ref{thm:A}. Propositions~\ref{prop:sigma3} and~\ref{prop:pnp} hold for every oracle; they are relativized forms of known arguments, see Section~\ref{sec:related}.

\subsection{Easy and hard circuits}

Let $A$ be an oracle with $\DP^A=\coDP^A$. By Lemma~\ref{lem:hard} the language $\{\langle P\rangle:E^A_P=1\}$ is in $\coDP^A=\DP^A$. So there are $\NP^A$ predicates $\mathsf P$ and $\mathsf Q$ on pairs with
\begin{equation}\label{eq:PQ}
   E^A_{(X,Y)}=1\iff\mathsf P(X,Y)\text{ and not }\mathsf Q(X,Y)\qquad\text{for all pairs }(X,Y).
\end{equation}
We fix polynomial-time verifiers for $\mathsf P$ and $\mathsf Q$ and speak of \emph{certificates} for $\mathsf P(X,Y)$ and $\mathsf Q(X,Y)$.
For $m\ge1$ let $\mathcal C_m$ be the set of oracle circuits of size at most $m$. A circuit $Y\in\mathcal C_m$ is \emph{easy at $m$} if $\mathsf Q(X,Y)$ holds for some $X\in\mathcal C_m$, and \emph{hard at $m$} if $\SAT^A(Y)=0$ and $Y$ is not easy at $m$.

\begin{lemma}\label{lem:easyhard}
\textup{(a)} If $Y$ is easy at $m$, then $\SAT^A(Y)=0$.
\textup{(b)} If $Y$ is hard at $m$, then for every $X\in\mathcal C_m$: $\mathsf P(X,Y)$ holds if and only if $\SAT^A(X)=0$.
\end{lemma}

\begin{proof}
(a) If $\mathsf Q(X,Y)$ holds, then $E^A_{(X,Y)}=0$ by \eqref{eq:PQ}, so $\SAT^A(X)=1$ and $\SAT^A(Y)=0$.
(b) For $X\in\mathcal C_m$, $\mathsf Q(X,Y)$ fails, so $\mathsf P(X,Y)$ is equivalent to $E^A_{(X,Y)}=1$, which is equivalent to $\SAT^A(X)=0$ because $\SAT^A(Y)=0$.
\end{proof}

\subsection{The third level}

\begin{proposition}\label{prop:sigma3}
If $\DP^A=\coDP^A$, then $\PH^A=\Sig3=\Pii3$.
\end{proposition}

\begin{proof}
An \emph{advice} for $m$ is either the symbol $0$ or a pair $(1,Y_0)$ with $Y_0\in\mathcal C_m$. For an advice $\alpha$ and $Z\in\mathcal C_m$, a \emph{refutation of $Z$ under $\alpha$} is:
if $\alpha=0$, a circuit $X\in\mathcal C_m$ together with a certificate for $\mathsf Q(X,Z)$; if $\alpha=(1,Y_0)$, a certificate for $\mathsf P(Z,Y_0)$.
Refutations have polynomial length and can be checked in polynomial time with oracle $A$. Call $\alpha$ \emph{sound} if no $Z\in\mathcal C_m$ with $\SAT^A(Z)=1$ has a refutation under $\alpha$, and \emph{complete} if every $Z\in\mathcal C_m$ with $\SAT^A(Z)=0$ has one.
A sound and complete advice exists: if some $Y_0\in\mathcal C_m$ is hard at $m$, take $\alpha=(1,Y_0)$ and use Lemma~\ref{lem:easyhard}(b); otherwise every unsatisfiable $Z\in\mathcal C_m$ is easy at $m$, and $\alpha=0$ works by Lemma~\ref{lem:easyhard}(a).

Let $B\in\Pii3$, say $x\in B\iff\forall u\,\exists v\,\forall w\ D^A(x,u,v,w)$ with polynomially bounded quantifiers and a polynomial-time oracle machine $D$. By Fact~\ref{fact:cl} there are circuits $Z_{x,u,v}$ of size at most $m=m(|x|)$,
$m$ a polynomial, with $\SAT^A(Z_{x,u,v})=1$ iff $\exists w\,\neg D^A(x,u,v,w)$. Thus $x\in B$ iff $\forall u\,\exists v\ \SAT^A(Z_{x,u,v})=0$. Consider the statement
\begin{quote}
there is an advice $\alpha$ for $m$ such that (1) for all $Z\in\mathcal C_m$, all inputs $z$ and all strings $c$: not both $Z^A(z)=1$ and $c$ is a refutation of $Z$ under $\alpha$; and
(2) for all $u$ there are $v$ and $c$ such that $c$ is a refutation of $Z_{x,u,v}$ under $\alpha$.
\end{quote}
It has the form $\exists\forall\exists$ with a polynomial-time matrix relative to $A$, so it defines a language in $\Sig3$. If $x\in B$, a sound and complete advice satisfies (1) and (2).
Conversely, if $\alpha$ satisfies (1) and (2), then $\alpha$ is sound by (1), so (2) gives for every $u$ some $v$ with $\SAT^A(Z_{x,u,v})=0$; hence $x\in B$. Therefore $\Pii3\subseteq\Sig3$, and the hierarchy collapses to $\Sig3=\Pii3$.
\end{proof}

\subsection{Adaptive queries}

\begin{lemma}\label{lem:parallel}
Let $\DP^A=\coDP^A$. Let $B$ be a language for which there are polynomial-time computable functions $x\mapsto(Y_1,\dots,Y_k)$, a list of oracle circuits, and $g$ such that
$x\in B\iff g(x,\SAT^A(Y_1),\dots,\SAT^A(Y_k))=1$. Then $B\in\DP^A$.
\end{lemma}

\begin{proof}
Let $m=m(|x|)$ be a polynomial bound on the sizes of $Y_1,\dots,Y_k$; easy and hard refer to this $m$. Consider the following three $\NP^A$ predicates of $x$.
\begin{itemize}
\item $\mathsf C(x)$: every $Y_i$ is satisfiable or easy. (Guess, for each $i$, a satisfying input or a circuit $X\in\mathcal C_m$ with a certificate for $\mathsf Q(X,Y_i)$.)
\item $\mathsf N_1(x)$: there are such satisfying inputs and certificates for all $i$, and $g(x,a_1,\dots,a_k)=1$, where $a_i=1$ iff a satisfying input was given for $Y_i$.
\item $\mathsf N_2(x)$: there are a partition of $\{1,\dots,k\}$ into three sets $I_{\mathrm s},I_{\mathrm e},I_{\mathrm r}$, satisfying inputs for the $Y_i$ with $i\in I_{\mathrm s}$, circuits and certificates showing that $Y_i$ is easy for $i\in I_{\mathrm e}$,
and certificates for $\mathsf P(Y_i,Y_{i'})$ for all $i,i'\in I_{\mathrm r}$ (including $i=i'$), such that $g(x,a_1,\dots,a_k)=1$, where $a_i=1$ iff $i\in I_{\mathrm s}$.
\end{itemize}
By Lemma~\ref{lem:easyhard}(a) the answers $a_i$ in $\mathsf N_1$ are correct, so $\mathsf N_1(x)$ holds iff $\mathsf C(x)$ holds and $x\in B$.

Suppose $\mathsf C(x)$ fails. Then some $Y_{i_0}$ is hard. In any witness for $\mathsf N_2(x)$ we must have $i_0\in I_{\mathrm r}$, and then for every $i\in I_{\mathrm r}$ the certificate for $\mathsf P(Y_i,Y_{i_0})$ shows $\SAT^A(Y_i)=0$ by Lemma~\ref{lem:easyhard}(b).
So all answers $a_i$ are correct and $x\in B$. Conversely, if $x\in B$, let $I_{\mathrm s}$ consist of the satisfiable, $I_{\mathrm e}$ of the easy and $I_{\mathrm r}$ of the hard circuits among the $Y_i$; the certificates for $\mathsf P(Y_i,Y_{i'})$, $i,i'\in I_{\mathrm r}$, exist by Lemma~\ref{lem:easyhard}(b).
Thus, if $\mathsf C(x)$ fails, $\mathsf N_2(x)$ holds iff $x\in B$.

Altogether $x\in B$ iff $\mathsf N_1(x)$ or ($\mathsf N_2(x)$ and not $\mathsf C(x)$). This is a Boolean combination of $\NP^A$ predicates, so $B\in\BH^A$, and $\BH^A=\DP^A$ as in the proof of Lemma~\ref{lem:se-collapse}.
\end{proof}

\begin{proposition}\label{prop:pnp}
If $\DP^A=\coDP^A$, then $\cP^{\NP^A}=\cP^{\NP^A[2]}=\DP^A$.
\end{proposition}

\begin{proof}
$\DP^A\subseteq\cP^{\NP^A[2]}\subseteq\cP^{\NP^A}$ is clear. Let $B$ be decided by a deterministic polynomial-time machine $M$ with oracle $\SAT^A$.
We may assume that on inputs of length $\ell$ the machine makes exactly $k=k(\ell)$ queries, all of size at most $m=m(\ell)$. Fix $x$; easy and hard refer to $m$.

A \emph{certified prefix} of length $j\le k$ consists of answers $a_1,\dots,a_j$ and strings $c_1,\dots,c_j$ such that, if $Y_1,\dots,Y_j$ are the first $j$ queries of $M$ on $x$ when the earlier queries are answered by $a_1,a_2,\dots$,
then for each $i\le j$ either $a_i=1$ and $c_i$ is a satisfying input of $Y_i$, or $a_i=0$ and $c_i$ consists of a circuit $X\in\mathcal C_m$ and a certificate for $\mathsf Q(X,Y_i)$.
By Lemma~\ref{lem:easyhard}(a) the answers in a certified prefix are the true answers, so $Y_1,\dots,Y_j$ are the true first $j$ queries of $M$. For $0\le j\le k$ define the $\NP^A$ predicates
\begin{itemize}
\item $\mathsf A_j(x)$: there is a certified prefix of length $j$. Equivalently, each of the first $j$ true queries is satisfiable or easy.
\item $\mathsf B_j(x)$: there are a certified prefix of length $j$ and, if $j<k$, answers $a_{j+1},\dots,a_k$ and strings $c_{j+1},\dots,c_k$ such that, with $Y_{j+1},\dots,Y_k$ the further queries of $M$ under these answers,
for each $i>j$ either $a_i=1$ and $c_i$ is a satisfying input of $Y_i$, or $a_i=0$ and $c_i$ is a certificate for $\mathsf P(Y_i,Y_{j+1})$; and $M$ accepts $x$ with the answers $a_1,\dots,a_k$.
\end{itemize}
Clearly $\mathsf A_0(x)$ holds and $\mathsf A_{j+1}(x)$ implies $\mathsf A_j(x)$. Let $j^*$ be the largest $j\le k$ with $\mathsf A_j(x)$. We claim that $M$ accepts $x$ iff $\mathsf B_{j^*}(x)$.
For $j^*=k$ this is clear. Let $j^*<k$. The query $Y_{j^*+1}$ determined by a certified prefix of length $j^*$ is the true $(j^*+1)$-st query, and by maximality of $j^*$ it is neither satisfiable nor easy; so it is hard.
By Lemma~\ref{lem:easyhard}(b), for $X\in\mathcal C_m$ a certificate for $\mathsf P(X,Y_{j^*+1})$ exists iff $\SAT^A(X)=0$. Hence in any witness for $\mathsf B_{j^*}(x)$ all answers are true answers, so $M$ accepts $x$;
and if $M$ accepts $x$, the true answers can be equipped with the required strings.

Therefore $x\in B$ iff for some $j\le k$: $\mathsf A_j(x)$, not $\mathsf A_{j+1}(x)$, and $\mathsf B_j(x)$, where $\mathsf A_{k+1}$ is false. By Fact~\ref{fact:cl} the predicates $\mathsf A_j(x)$ and $\mathsf B_j(x)$ are of the form $\SAT^A(Y)=1$ for circuits $Y$
computable from $x$ and $j$ in polynomial time. So $B$ satisfies the hypothesis of Lemma~\ref{lem:parallel}, and $B\in\DP^A$.
\end{proof}

\subsection{Proof of Theorem~\ref{thm:main}}

Let $A$ be the oracle of Section~\ref{sec:oracle}.

(i) By Theorem~\ref{thm:A}(a) and Lemma~\ref{lem:se-collapse}, $\BH^A=\DP^A=\coDP^A$. If $\NP^A=\coNP^A$ held, then $\Sig2=\Pii2$, contradicting (ii).

(ii) $L^A\in\Sig2$ was noted in Section~\ref{sec:addresses}, and $L^A\notin\Pii2$ is Theorem~\ref{thm:A}(c). The existential witness is an empty row of the table of size $n$, which is unique by Theorem~\ref{thm:A}(b).

(iii) is Proposition~\ref{prop:sigma3}.

(iv) The equalities are Proposition~\ref{prop:pnp}. The language $\mathcal E^A=\{\langle P\rangle:E^A_P=1\}$ is in $\coDP^A=\DP^A$. Suppose it were in $\cP^{\NP^A[1]}$, decided by a machine $M$ with oracle $\SAT^A$ making at most one query, in time $p$.
Regarded as a machine with two oracles that ignores the first, $M$ is not affected by the modification in the definition of type $Q$.
So $(M,p)$ is a requirement of type $Q$, and Theorem~\ref{thm:A}(d) gives a pair $P$ on which $M$ errs. (The separation even holds for machines that may in addition query $A$ itself any number of times.)

(v) Let $B\in\DP^A=\coDP^A$ and let $f$ be as in Lemma~\ref{lem:hard}, so that $x\in B$ iff $S^A_1(f(x))=1$ and $S^A_2(f(x))=0$. Let $B_\sigma=\{x:S^A_\sigma(f(x))=1\}$; then $B=B_1\setminus B_2$.
The machine that guesses a witness $u$ and accepts iff $\slot(f(x),\sigma,u)\in A$ has exactly as many accepting paths as slot $\sigma$ of $f(x)$ contains strings of $A$.
By Theorem~\ref{thm:A}(a) this number is at most $2(s+2)^2$ for $\sigma=1$, where $s$ is the size of $f(x)$, and at most $1$ for $\sigma=2$. So $B_1\in\FewP^A$ and $B_2\in\UP^A$.

The final chain of inclusions follows: $\DP^A\subseteq\cP^{\NP^A}\subseteq\Sig2\cap\Pii2$, and $\Sig2\cap\Pii2\ne\Sig2$ by (ii). \hfill$\square$

\section{An open question}\label{sec:remarks}

Relative to $A$ one query to $\NP$ is weaker than two. Is there an oracle relative to which $\cP^{\NP[1]}=\cP^{\NP[2]}$ and $\cP^{\NP[1]}\neq\PH$?
By \cite{FPS} such an oracle would satisfy $\PH=\mathsf S^p_2$. It would also show that the theorem of \cite{TwoQueries}, that $\cP^{\NP[1]}=\cP^{\NP[2]}$ implies $\PH=\cP^{\NP[1]}$, fails relative to some oracle.

\section*{Acknowledgments}

The construction in this paper was found, and its proofs were written out and checked, with extensive use of AI systems (large language models).

\end{document}